\documentclass[11pt]{article}
\usepackage[margin=1in]{geometry}
\usepackage[utf8]{inputenc}
\usepackage[T1]{fontenc}
\usepackage{lmodern}
\usepackage{tikz}
\usetikzlibrary{arrows.meta,automata,positioning}
\usepackage{graphicx}
\usepackage{amssymb,amsmath,amsthm}
\usepackage{amsfonts}
\usepackage{enumitem}
\usepackage{mathtools}
\usepackage{hyperref}
\hypersetup{colorlinks=true,linkcolor=blue,citecolor=blue,urlcolor=blue}

\theoremstyle{plain}
\newtheorem{theorem}{Theorem}[section]
\newtheorem{lemma}[theorem]{Lemma}
\newtheorem{proposition}[theorem]{Proposition}
\newtheorem{corollary}[theorem]{Corollary}
\theoremstyle{definition}

\newtheorem{example}[theorem]{Example}
\newtheorem{remark}[theorem]{Remark}

\title{Coset-Based Construction of the Zappa--Sz\'ep Product and Mealy Automata: Classification of Output Maps and Covering Groups}
\author{Fırat Ateş\\ \small Department of Mathematics, Faculty of Science\\ \small Balıkesir University, 10145 Balıkesir, Turkey\\ \small \texttt{firat@balikesir.edu.tr}}
\date{}

\begin{document}
\maketitle

\begin{abstract}
We study Zappa--Sz\'ep products $G\bowtie F(X)$ and Mealy automata built from coset data: a group $G$, a subgroup $H\le G$, and a family of output maps $\theta_{x_{Ha}}\colon G\to G$, one for each right coset $Ha$, satisfying a cocycle rule. The relative presentation of $G$ with new generators $x_{Ha}$ and defining relations $x_{Ha}\,g=\theta_{x_{Ha}}(g)\,x_{Hag}$ defines a Zappa--Sz\'ep product and, at the same time, a Mealy automaton whose states are the cosets. Our main result computes the covering group of this automaton: it is isomorphic to $N_\kappa/H$, where $\kappa=\theta_{x_H}$ and $N_\kappa$ consists of the elements $\nu$ of the normalizer $N_G(H)$ with $\kappa(\nu a)=\kappa(\nu)\kappa(a)$ for all $a\in G$. Thus the covering group is a subgroup of $N_G(H)/H$; it is all of $N_G(H)/H$ for constant automorphisms, and for abelian $G$ we show that, under a mild condition, every subgroup of $G/H$ occurs; in particular, for $G=\mathbb Z_n$ with $n\ge5$ and $H\neq0$ the covering groups are exactly the subgroups of $G/H$. The admissible families are described by the single map $\kappa$, whose restriction to $H$ is a virtual endomorphism; we give a criterion for the output maps to be bijective, count the bijective families in the finite case, and show that each of them yields a bireversible automaton. If one output map is a homomorphism, then all output maps coincide with it. When the output maps are prescribed on generators, we give conditions on the defining relators under which they define a Zappa--Sz\'ep product; for cyclic quotients these conditions are necessary and sufficient.
\end{abstract}

\par
\footnotesize{2020 {\it Mathematics Subject Classification:} Primary 20E22; Secondary 20F05, 20M35, 68Q70.}
\par
\footnotesize{{\it Keywords and Phrases:} Zappa--Sz\'ep products, cosets, Mealy automata, covering group, cocycle.}
\normalsize

\section{Introduction}
It is well known that the semidirect product of two groups generalizes their direct product by allowing one of the factors to act on the other, under the assumption that at least one of the factors is normal. The \textit{Zappa--Sz\'ep product} provides a further generalization of the semidirect product, in which neither of the factors is required to be normal. For this reason, the Zappa--Sz\'ep product is sometimes also referred to as a \textit{bilateral semidirect product} (see, for example, \cite{Kunze}). It was introduced independently by G.~Zappa and J.~Sz\'ep \cite{Szep,Szep2,Zappa}. In recent years, several approaches have emerged that reinterpret Zappa--Sz\'ep type constructions through combinatorial and dynamical structures associated with group actions. The present coset--based construction is closely related to Schreier graphs and automaton groups, where group actions on coset spaces are encoded by finite--state transducers. Such viewpoints naturally appear in the theory of self--similar and automaton groups, and provide a bridge between group presentations, rewriting systems, and Mealy automata (see, for instance,~\cite{Nekrashevych, BartholdiSilva2021,AntonenkoBerkovich2007}).

To improve the readability of this paper, we briefly recall the definition and basic properties of the Zappa--Sz\'ep product of groups. Let $G$ be a group with subgroups $A$ and $K$. The group $G$ is said to be the \textit{internal Zappa--Sz\'ep product} of $A$ and $K$ if $G = AK$ and $A \cap K = \{1\}$.

In this case, there exist two \textit{mutual actions}
\[
\begin{array}{ccc}
\triangleright : K \times A \rightarrow A & \text{and}  & \triangleleft : K \times A \rightarrow K, \\
 (k,a) \longmapsto k \triangleright a & & (k,a) \longmapsto k \triangleleft a,
\end{array}
\]
satisfying the axioms
\begin{equation}\label{zapax1}
k \triangleleft (a_{1}a_{2})=(k \triangleleft a_{1}) \triangleleft a_{2},
\end{equation}
\begin{equation}\label{zapax2}
k \triangleright (a_{1}a_{2})=(k \triangleright a_{1})((k \triangleleft a_{1}) \triangleright a_{2}),
\end{equation}
\begin{equation}\label{zapax3}
(k_{1}k_{2}) \triangleright a=k_{1} \triangleright (k_{2} \triangleright a),
\end{equation}
\begin{equation}\label{zapax4}
(k_{1}k_{2}) \triangleleft a=(k_{1} \triangleleft (k_{2} \triangleright a))(k_{2} \triangleleft a),
\end{equation}
\begin{equation}\label{zapax5}
1 \triangleleft a=1,\quad k \triangleleft 1=k,
\end{equation}
\begin{equation}\label{zapax6}
k \triangleright 1=1,\quad 1 \triangleright a=a,
\end{equation}
for all $a,a_{1},a_{2} \in A$ and $k,k_{1},k_{2} \in K$.
Using these actions, one defines a binary operation on the set $A \times K$ by
\begin{equation}\label{mul}
(a_{1},k_{1})(a_{2},k_{2})
=
\big(a_{1}(k_{1} \triangleright a_{2}), (k_{1} \triangleleft a_{2})k_{2}\big).
\end{equation}
Under the above axioms, this operation turns $A \times K$ into a group, called the \textit{external Zappa--Sz\'ep product} of $A$ and $K$, and denoted by $A \bowtie K$.

Brin \cite{Brin} and Lavers \cite{Lavers} defined a standard presentation for the Zappa--Sz\'ep product of groups by proving a version of the following result.
\begin{proposition} \label{lave}
Let $\langle X \; ; \; S \rangle$ and $\langle Y \; ; \; R \rangle$ be presentations of the groups $K$ and $A$, respectively, with $X \cap Y = \emptyset$. Then a presentation for the Zappa--Sz\'ep product on $X \times Y$ is
\begin{equation}
\mathcal{P}_{A \bowtie K} 
=
\langle X, Y \; ; \; R, S, T_{xy} \rangle,
\end{equation}
in which $T_{xy}$ consists of relations of the form $xy = (x \triangleright y)(x \triangleleft y)$
for  $x \in X,\; y \in Y$.
\end{proposition}
\par 
For further details on Zappa--Sz\'ep products, we refer the reader to \cite{Agore}, \cite{AtesKarpuzCevik}, \cite{Brin}, \cite{Kunze}, \cite{Lawson}, \cite{Szep}, \cite{Szep2} and \cite{Zappa}.
\par
Zappa--Sz\'ep products arise naturally in several parts of algebra. Whenever a group $G$ has subgroups $A$ and $K$ with $G=AK$ and $A\cap K=\{1\}$, it is the Zappa--Sz\'ep product of $A$ and $K$; for instance, the symmetric group $S_n$ is the Zappa--Sz\'ep product of the stabiliser $S_{n-1}$ of a point and the cyclic subgroup generated by an $n$-cycle, and for $n\ge4$ neither factor is normal. In the theory of Hopf algebras, Takeuchi's matched pairs of groups \cite{Takeuchi} and Majid's bicrossproduct construction \cite{Majid} are built on exactly such mutual actions, and they produce large classes of noncommutative and noncocommutative Hopf algebras. Brin's systematic study of the product \cite{Brin} was motivated by Thompson's groups, whose analysis rests on describing them as groups of fractions of monoids that are, in most cases, Zappa--Sz\'ep products of simpler monoids. Self-similar group actions are Zappa--Sz\'ep products of a free monoid and a group \cite{Lawson}, and Zappa--Sz\'ep products of semigroups have been used to construct $C^*$-algebras that bring several known classes, including those of self-similar actions, into a single framework \cite{BRRW}. The present paper contributes to the automata-theoretic side of this picture.
\par
The goal of this paper is to establish a connection between coset-based constructions, Zappa--Sz\'ep products, and Mealy automata. We propose a framework in which cosets appear as the states of a Mealy automaton, while the two mutual actions defining the Zappa--Sz\'ep product are realized as the input--output rules of the automaton. The point of the construction is that the Zappa--Sz\'ep product and the automaton are read off from the same relative presentation: the unique normal form $g\,w$ ($g\in G$, $w\in F(X)$) of the elements of $G\bowtie F(X)$ corresponds to the splitting of a transition into an output letter and a target state (Proposition~\ref{mealy-monte}).

\textbf{Main results.} Let $G$ be a group, $H\le G$, and let $\theta=(\theta_{x_{Ha}})$ be a family of maps satisfying the cocycle rule \eqref{coset4}. Put $\kappa=\theta_{x_H}$.
\begin{enumerate}[label=(\arabic*)]
\item \emph{Covering group} (Theorem~\ref{prop:cov-action}). The covering group of the associated Mealy automaton is $N_\kappa/H$, a subgroup of $N_G(H)/H$. Equality holds for constant automorphisms and fails in general. For abelian $G$, every subgroup $K/H$ of $G/H$ satisfying a mild condition is the covering group of a suitable family (Proposition~\ref{prop:realize}); for $G=\mathbb Z_n$ with $n\ge5$ and $H\neq0$ every subgroup of $G/H$ occurs (Corollary~\ref{cor:cyclic-spectrum}). Explicit finite and infinite examples are also given.
\item \emph{Bijective families} (Theorem~\ref{thm:classification}). The admissible families correspond to the maps $\kappa$ with $\kappa(hg)=\kappa(h)\kappa(g)$ for $h\in H$, via $\theta_{x_{Ha}}(g)=\kappa(a)^{-1}\kappa(ag)$; all output maps are bijective if and only if $\kappa|_H$ is injective and $\kappa$ maps a transversal onto a transversal of $\kappa(H)$. For finite $G$ the number of such families is $|\mathrm{Inj}(H,G)|\,(m-1)!\,|H|^{m-1}$, where $m=[G:H]$. This is closely related to the classical coset-tree description of self-similar actions through virtual endomorphisms (see the paragraph following this list and Remark~\ref{rem:virtual}). If one $\theta_{x_{Ha}}$ is a homomorphism, then all output maps are equal (Corollary~\ref{cor:dichotomy}); hence exactly $|\mathrm{Aut}(G)|$ of these families have homomorphic output maps, and in all the others no output map is a homomorphism.
\item \emph{Bireversibility} (Proposition~\ref{prop:bireversible}). Every bijective family gives a bireversible Mealy automaton, so the count of Theorem~\ref{thm:classification}(d) also counts a family of bireversible automata.
\item \emph{A remark on automaton groups} (Proposition~\ref{thm:autgroup}). We also observe that the group generated by the states of the automaton is isomorphic to the permutation group generated by the output maps, hence finite when $G$ is finite.
\item \emph{Output maps on generators} (Propositions~\ref{thm:coset-permutation-ZS} and~\ref{prop:cyclic-converse}). When the output maps are prescribed on a generating set, explicit conditions on the defining relators ensure that they define a Zappa--Sz\'ep product; for cyclic quotients these conditions are necessary and sufficient. The construction applies verbatim to arbitrary finite right $G$-sets, which reduce to coset spaces orbit by orbit (Remark~\ref{rem:orbits}).
\end{enumerate}
\par
The connection between Zappa--Sz\'ep products and automata has been observed before. Gilbert and Wazzan \cite{GilbertWazzan2008} relate Zappa--Sz\'ep products of bands and groups to automata theory (via Billhardt's $\lambda$-semidirect product). Closer to the present setting, self-similar group actions are known to be Zappa--Sz\'ep products $X^*\bowtie G$ \cite{Lawson}, with the restriction maps $g\mapsto g|_x$ satisfying $(gh)|_x=g|_{h\cdot x}\,h|_x$; for right actions this rule reads $(g_1g_2)|_x=g_1|_x\,g_2|_{x\cdot g_1}$, which is exactly the cocycle rule \eqref{coset4}; no homomorphism condition is imposed on these maps (see \cite{Nekrashevych}). Moreover, when $G$ acts transitively on the alphabet, such an action is determined by a subgroup of index $|X|$ together with a virtual endomorphism of $G$ and a transversal (this is the description of self-similar actions through virtual endomorphisms, see \cite[Section~2.5]{Nekrashevych}; the coset tree of a chain of subgroups is described in \cite[Section~2.1]{Sidki}). Our map $\rho=\kappa|_H$ is this virtual endomorphism, and Theorem~\ref{thm:classification} can be regarded as a reformulation of that construction, adapted to the relative presentation with defining relations $x_{Ha}\,g=\theta_{x_{Ha}}(g)\,x_{Hag}$ and supplemented with the bijectivity criterion and the count of bijective families. In the language of automaton groups, bijectivity of all $\theta_{x_{Ha}}$ means that the underlying self-similar action is \emph{reversible}, and the Mealy automaton $\mathcal A$ studied here is the dual of the corresponding (infinite-state) automaton with state set $G$.
\par
To the best of our knowledge, the computation of the covering group of $\mathcal A$ as $N_\kappa/H$ (Theorem~\ref{prop:cov-action}), the realization of the intermediate subgroups as covering groups (Proposition~\ref{prop:realize}) and the count of bijective families in Theorem~\ref{thm:classification}(d) do not appear in the literature; part (c) of that theorem refines the known relation between reversibility and injective virtual endomorphisms (Remark~\ref{rem:virtual}).
\par
The paper is organized as follows. In Section~2 we construct the Zappa--Sz\'ep product $G\bowtie F(X)$ from the coset data (Theorem~\ref{main-theorem}), classify the admissible families of output maps and count the bijective ones (Theorem~\ref{thm:classification}), and prove the dichotomy for homomorphic output maps (Corollary~\ref{cor:dichotomy}); Subsection~\ref{sec:coset-permutation-ZS} treats output maps prescribed on generators, first for arbitrary finite $G$-sets and then for cyclic quotients. In Section~3 we associate a Mealy automaton with the construction, show that it is bireversible (Proposition~\ref{prop:bireversible}), identify the group it generates (Proposition~\ref{thm:autgroup}) and compute its covering group (Theorem~\ref{prop:cov-action}), which for abelian $G$ can be any intermediate subgroup (Proposition~\ref{prop:realize}); we also show that the covering group bounds the endomorphism algebras of the linear representations obtained from the cocycle rule (Proposition~\ref{prop:linrep}). Section~4 contains concluding remarks.

\section{Coset-based construction of a Zappa--Sz\'ep product} \label{sec:coset-based-construction}
Let $G$ be a group and $H$ be a subgroup of $G$. Let $T$ be the set of right cosets of $H$ in $G$ (we assume that $1\in G$ is the element of $T$ representing the coset $H$). Let $X$ be a set in one-to-one correspondence $x_{Ha}\leftrightarrow Ha$ with $T$ for $a\in G$. Consider the following map
\begin{equation}\label{coset1}
\begin{aligned}
\triangleleft &: X \times G \to X \\
               & (x_{Ha},g) \mapsto x_{Ha} \triangleleft g=x_{Hag}
\end{aligned}
\end{equation}
for each $g\in G$. Then we have 
\begin{equation}\label{coset2}
\begin{aligned}
(x_{Ha}\triangleleft g_1)\triangleleft g_2=x_{Hag_1} \triangleleft g_2= x_{Hag_1g_2}=x_{Ha}\triangleleft g_1g_2\\
\end{aligned}
\end{equation}
for $g_1,g_2\in G$. Since we have $x_{Ha}\triangleleft 1=x_{Ha}$, we say that $G$ acts on $X$ from the right.

For $a,g \in G$, consider the following map:
\begin{equation}\label{coset3}
\begin{aligned}
\triangleright &: X \times G \to G \\
               & (x_{Ha},g) \mapsto x_{Ha} \triangleright g=\theta_{x_{Ha}}(g)
\end{aligned}
\end{equation}
such that $\theta_{x_{Ha}}$ is a bijection from $G$ to $G$. 
Here $\theta: F(X) \to G^G$ denotes the map from the free group $F(X)$ to the set 
$G^G$ of all maps from $G$ to $G$, defined on generators by 
$\theta(x_{Ha}) = \theta_{x_{Ha}}$ and extended to words by 
$\theta_{w} = \theta_{x_1}\theta_{x_2}\cdots\theta_{x_n}$ for 
$w = x_1x_2\cdots x_n \in F(X)$.
We assume that this map satisfies the following property (the cocycle rule) 
with the right action given by (\ref{coset1}). For each $g_1,g_2\in G$ and $x_{Ha}\in X$, 
\begin{equation}\label{coset4}
\begin{aligned}
\theta_{x_{Ha}}(g_1g_2)=\theta_{x_{Ha}}(g_1)\theta_{x_{Hag_1}}(g_2). \\
\end{aligned}
\end{equation}

Note that this gives us 
\begin{equation}\label{coset5}
\begin{aligned}
x_{Ha}\triangleright g_1g_2=(x_{Ha}\triangleright g_1)((x_{Ha}\triangleleft g_1)\triangleright g_2).\\
\end{aligned}
\end{equation}
Moreover, for the identity element $1 \in G$, we have $\theta_{x_{Ha}}(1)=\theta_{x_{Ha}}(1)\theta_{x_{Ha}}(1)$ by (\ref{coset4}). Hence it follows that $\theta_{x_{Ha}}(1)=1$. Also we get $$x_{Ha}\triangleleft gg^{-1}=(x_{Ha}\triangleleft g)\triangleleft g^{-1}=x_{Hag}\triangleleft g^{-1}=x_{Ha gg^{-1}}=x_{Ha}$$ for $x_{Ha}\in X$ and $g\in G$ by (\ref{coset2}).
Thus, the identity element acts trivially on the coset representatives; namely,
\begin{equation}\label{coset6}
x_{Ha} \triangleright 1 = 1
\quad \text{and} \quad
x_{Ha} \triangleleft 1 = x_{Ha}.
\end{equation}

Let $X^{-1}=\{x_{Ha}^{-1} \mid x_{Ha}\in X\}$ be a set in one-to-one correspondence with $X$ via
$x_{Ha}\leftrightarrow x_{Ha}^{-1}$.
Recall that the free group $F(X)$ consists of all reduced words over the alphabet
$X\cup X^{-1}$, subject to the relations
\[
\bigl((x_{Ha})^{-1}\bigr)^{-1}=x_{Ha},
\qquad
x_{Ha}x_{Ha}^{-1}=x_{Ha}^{-1}x_{Ha}=1,
\]
where $1$ denotes the identity element of $F(X)$.

We define $\theta_{x_{Ha}^{-1}}:=\theta_{x_{Ha}}^{-1}$.
Moreover, for a word $w=x_1x_2\cdots x_n \in F(X),
\:\:(x_1,x_2,\ldots,x_n \in X\cup X^{-1})$,
we define
\begin{equation} \label{xx}
\theta_w:=\theta_{x_1}\theta_{x_2}\cdots\theta_{x_n},
\end{equation} 
where $\theta_1$ denotes the identity map on $G$. 
Since every $\theta_{x_{Ha}}$ is a bijection of $G$, the universal property of the free group shows that $w\mapsto\theta_w$ is a well-defined homomorphism $F(X)\to\mathrm{Sym}(G)$; in other words, \eqref{xx} does not depend on the word representing $w$, and
\begin{equation}\label{left-action}
w\triangleright g:=\theta_w(g)\qquad(w\in F(X),\ g\in G)
\end{equation}
is a left action of $F(X)$ on $G$. In particular $1\triangleright g=g$ for $g\in G$. We can now state the following lemma.
\begin{lemma}\label{cv1} For every relation $r=g_1g_2\cdots g_n=1$ in $G$ and for the cancellation relations 
$
x_{Ha}x_{Ha}^{-1}=1
\:\:\text{and}\:\:
x_{Ha}^{-1}x_{Ha}=1
$ in $F(X)$, we have
$$
\theta_{x_{Ha}}\bigl(\theta_{x^{-1}_{Ha}}(g)\bigr)
=
\theta_{x^{-1}_{Ha}}\bigl(\theta_{x_{Ha}}(g)\bigr)
=g,
$$
$$
\theta_{x_{Ha}}(g_1)\,
   \theta_{x_{Hag_1}}(g_2)\,
   \theta_{x_{Hag_1g_2}}(g_3)\cdots
   \theta_{x_{Hag_1g_2\cdots g_{n-1}}}(g_n)=1$$ and
$$
(\cdots((x_{Ha}\triangleleft g_1)\triangleleft g_2)\cdots \triangleleft g_n)=x_{Ha}
$$
where $x_{Ha}\in X$ and $g,g_1,g_2,\cdots, g_n \in G$.
\end{lemma}
\begin{proof} We know that $\theta_1(g)=g$ for each $g\in G$. Then we get
$$
\theta_1(g)=\theta_{x_{Ha}x_{Ha}^{-1}}(g)=\theta_{x_{Ha}}\bigl(\theta_{x^{-1}_{Ha}}(g)\bigr)=g
$$
and
$$
\theta_1(g)=\theta_{x^{-1}_{Ha}x_{Ha}}(g)=\theta_{x^{-1}_{Ha}}\bigl(\theta_{x_{Ha}}(g)\bigr)=g
$$
by (\ref{xx}). For every relation $r=g_1g_2\cdots g_n=1$ in $G$, since we have $\theta_{x_{Ha}}(1)=1$ by (\ref{coset6}),
$$
1=\theta_{x_{Ha}}(r)=\theta_{x_{Ha}}(g_1)\,
   \theta_{x_{Hag_1}}(g_2)\,
   \theta_{x_{Hag_1g_2}}(g_3)\cdots
   \theta_{x_{Hag_1g_2\cdots g_{n-1}}}(g_n)$$ 
for $g_1,g_2,\cdots, g_n \in G$ and $x_{Ha}\in X$ by (\ref{coset4}). Also we have
$$
(\cdots((x_{Ha}\triangleleft g_1)\triangleleft g_2)\cdots \triangleleft g_n)=x_{Hag_1g_2\cdots g_n}=x_{Ha}
$$
by (\ref{coset2}).
\end{proof}
\par
We assume that, for each $x_{Ha}^{-1}\in X^{-1}$ and $g\in G$,
\begin{equation}\label{coset7}
x_{Ha}^{-1} \triangleright g
= \theta_{x_{Ha}^{-1}}(g),
\end{equation}
and
\begin{equation}\label{coset8}
x_{Ha}^{-1} \triangleleft g
= \bigl(x_{Ha}\triangleleft \theta_{x_{Ha}^{-1}}(g)\bigr)^{-1}.
\end{equation}
Note that $\bigl(x_{Ha}\triangleleft \theta_{x_{Ha}^{-1}}(g)\bigr)^{-1}=x_{Ha\theta_{x_{Ha}^{-1}}(g)}^{-1}.$ Thus we have the following lemma.

\begin{lemma}\label{gact}
The group $G$ acts on $X^{-1}$ via the operation defined in~\eqref{coset8}.
\end{lemma}

\begin{proof}
Consider
$\theta_{x_{Ha}}(g_1g_2)=\theta_{x_{Ha}}(g_1)\theta_{x_{Hag_1}}(g_2)$ by (\ref{coset4}) for each $g_1,g_2\in G$ and $x_{Ha}\in X$. Here take $g_1=\theta_{x_{Ha}^{-1}}(g)$ and $g_2=\theta_{x_{Ha}^{-1}\triangleleft g}(g^{\prime})\:\:(g,g'\in G)$. Then we get
\[
\begin{aligned}
\theta_{x_{Ha}}\!\Big(
\theta_{x_{Ha}^{-1}}(g)\,
\theta_{x_{Ha}^{-1}\triangleleft g}(g')
\Big)
&=
\theta_{x_{Ha}}\!\big(\theta_{x_{Ha}^{-1}}(g)\big)\;
\theta_{\,x_{Ha}\triangleleft \theta_{x_{Ha}^{-1}}(g)}\!
\big(\theta_{x_{Ha}^{-1}\triangleleft g}(g')\big) \\[4pt]
&=
\theta_{x_{Ha}}\!\big(\theta_{x_{Ha}^{-1}}(g)\big)\;
\theta_{\,\big(x_{Ha}^{-1}\triangleleft g\big)^{-1}}\!
\big(\theta_{x_{Ha}^{-1}\triangleleft g}(g')\big)
=gg'
\end{aligned}
\]
by (\ref{coset8}) and Lemma \ref{cv1}.
Since $\theta_{x_{Ha}}$ is bijective, we get
\begin{equation}\label{ters1}
\theta_{x_{Ha}^{-1}}(gg')
=
\theta_{x_{Ha}^{-1}}(g)\,
\theta_{x_{Ha}^{-1}\triangleleft g}(g')
\end{equation}
for each $x_{Ha}^{-1}\in X^{-1}$. Thus we can compute
\begin{equation*} 
\begin{aligned}
 (x_{Ha}^{-1}\triangleleft g)\triangleleft g'
   &= \bigl(x_{Ha}\triangleleft \theta_{x_{Ha}^{-1}}(g)\bigr)^{-1}\triangleleft g'
      &&\text{by (\ref{coset8})} \\[6pt]
   &= \Bigl(\bigl(x_{Ha}\triangleleft \theta_{x_{Ha}^{-1}}(g)\bigr)
          \triangleleft \theta_{(x_{Ha}\triangleleft \theta_{x_{Ha}^{-1}}(g))^{-1}}(g')\Bigr)^{-1}
      &&\text{by (\ref{coset8})} \\[6pt]
   &= \Bigl(x_{Ha}\triangleleft 
          \theta_{x_{Ha}^{-1}}(g)\,
          \theta_{\,x_{Ha}^{-1}\triangleleft g}(g')\Bigr)^{-1}
      &&\text{by (\ref{coset2}) and (\ref{coset8})} \\[6pt]
   &= \bigl(x_{Ha}\triangleleft 
          \theta_{x_{Ha}^{-1}}(gg')\bigr)^{-1}
      &&\text{by (\ref{ters1})} \\[6pt]
   &= x_{Ha}^{-1}\triangleleft (gg').
      &&\text{by (\ref{coset8})}
\end{aligned}
\end{equation*}
This gives us 
\begin{equation} \label{aa1}
\begin{aligned}
 (x_{Ha}^{-1}\triangleleft g)\triangleleft g'= x_{Ha}^{-1}\triangleleft g g'.
 \end{aligned}
\end{equation}
At this point we show that for each $g\in G$
\begin{equation}\label{ters2}
\theta_{x_{Ha}^{-1}}(g)^{-1}
=
\theta_{x_{Ha}^{-1}\triangleleft\: g}(g^{-1}).
\end{equation}
We know that
$
1=\theta_{x_{Ha}}(g'g'^{-1})=\theta_{x_{Ha}}(g')\theta_{x_{Hag'}}(g'^{-1})
$
by (\ref{coset4}) and (\ref{coset6}) for each $g'\in G$. This shows that 
\begin{equation}\label{ters21}
\theta_{x_{Ha}}(g')^{-1}=\theta_{x_{Hag'}}(g'^{-1}).
\end{equation}
Replacing $g'$ by $\theta_{x_{Ha}^{-1}}(g)$ in (\ref{ters21}), we get
$$
\theta_{x_{Ha\theta_{x_{Ha}^{-1}}(g)}}(\theta_{x_{Ha}^{-1}}(g)^{-1})=\theta_{x_{Ha}}(\theta_{x_{Ha}^{-1}}(g))^{-1}=g^{-1}.
$$ 
Since $\theta_{x_{Ha\theta_{x_{Ha}^{-1}}(g)}}$ is bijective, we have 
\[
\begin{aligned}
\theta_{x_{Ha}^{-1}}(g)^{-1}=\theta_{(x_{Ha\:\theta_{x_{Ha}^{-1}}(g)})^{-1}} (g^{-1})
&=\theta_{(x_{Ha \triangleleft   \:\theta_{x_{Ha}^{-1}}(g)})^{-1}} (g^{-1}) \\
=\theta_{x_{Ha}^{-1} \triangleleft \:g} (g^{-1})
\end{aligned}                      
\]
by (\ref{coset8}).

Now, we consider the following
\[
\begin{aligned}
x_{Ha}^{-1}\triangleleft 1
&=x_{Ha}^{-1}\triangleleft gg^{-1}=(x_{Ha}^{-1}\triangleleft g)\triangleleft g^{-1} &&\text{by (\ref{aa1})} \\[6pt]
&= \bigl(x_{Ha}\triangleleft \theta_{x_{Ha}^{-1}}(g)\bigr)^{-1}\triangleleft g^{-1} &&\text{by (\ref{coset8})} \\[6pt]
&= \Bigl(
\bigl(x_{Ha}\triangleleft \theta_{x_{Ha}^{-1}}(g)\bigr)
\triangleleft
\theta_{\,(x_{Ha}\triangleleft \theta_{x_{Ha}^{-1}}(g))^{-1}}(g^{-1}) 
\Bigr)^{-1} &&\text{by (\ref{coset8})} \\[6pt]
&= \Bigl(
\bigl(x_{Ha}\triangleleft \theta_{x_{Ha}^{-1}}(g)\bigr)
\triangleleft
\theta_{\,x_{Ha}^{-1}\triangleleft g}(g^{-1})
\Bigr)^{-1} &&\text{by (\ref{coset8})} \\[6pt]
&=\Bigl(
\bigl(x_{Ha}\triangleleft \theta_{x_{Ha}^{-1}}(g)\bigr)
\triangleleft
\theta_{\,x_{Ha}^{-1}}(g)^{-1}
\Bigr)^{-1}  &&\text{by (\ref{ters2})}\\
&=\Bigl(
x_{Ha}\triangleleft \theta_{x_{Ha}^{-1}}(g)
\theta_{\,x_{Ha}^{-1}}(g)^{-1}
\Bigr)^{-1}=(x_{Ha} \triangleleft 1)^{-1}=x_{Ha}^{-1}. &&\text{by (\ref{coset6}) and (\ref{aa1})} \\[6pt]
\end{aligned}
\]
Thus we get 
\begin{equation}\label{ters3}
x_{Ha}^{-1}\triangleleft 1 = x_{Ha}^{-1}.
\end{equation}
Hence, $\triangleleft$ defines a right action of $G$ on $X^{-1}$.
\end{proof}
\par
Now consider Lemma~\ref{gact}. Hence we have
$$
\theta_{x_{Ha}^{-1}}(1)=\theta_{x_{Ha}^{-1}}(1)\,
\theta_{x_{Ha}^{-1}\triangleleft 1}(1)= \theta_{x_{Ha}^{-1}}(1)\theta_{x_{Ha}^{-1}}(1) 
$$
by (\ref{ters1}) and (\ref{ters3}). This gives us $\theta_{x_{Ha}^{-1}}(1)=1$ and so 
\begin{equation}\label{ters55}
x_{Ha}^{-1}\triangleright 1=1.
\end{equation}
Now we can give the following lemma.
\begin{lemma}\label{cvv1} For every relation $r=g_1g_2\cdots g_n=1$ in $G$, we have
$$
 \theta_{x_{Ha}^{-1}}(g_1)\,
   \theta_{x_{Ha}^{-1}\triangleleft g_1}(g_2)\,
   \theta_{x_{Ha}^{-1}\triangleleft g_1g_2}(g_3)\cdots
   \theta_{x_{Ha}^{-1}\triangleleft g_1g_2\cdots g_{n-1}}(g_n)=1
	$$
and
$$
(\cdots((x^{-1}_{Ha}\triangleleft g_1)\triangleleft g_2)\cdots \triangleleft g_n)=x^{-1}_{Ha}
$$
where $x^{-1}_{Ha}\in X^{-1}$ and $g_1,g_2,\cdots, g_n \in G$.
\end{lemma}
\begin{proof} 
For every relation $r=g_1g_2\cdots g_n=1$ in $G$, since we have $\theta_{x_{Ha}^{-1}}(1)=1$ for each $x^{-1}_{Ha}\in X^{-1}$ by (\ref{ters55}),
$$
 1=\theta_{x^{-1}_{Ha}}(r)=\theta_{x_{Ha}^{-1}}(g_1)\,
   \theta_{x_{Ha}^{-1}\triangleleft g_1}(g_2)\,
   \theta_{x_{Ha}^{-1}\triangleleft g_1g_2}(g_3)\cdots
   \theta_{x_{Ha}^{-1}\triangleleft g_1g_2\cdots g_{n-1}}(g_n)
	$$
and
$$
(\cdots((x^{-1}_{Ha}\triangleleft g_1)\triangleleft g_2)\cdots \triangleleft g_n)=x^{-1}_{Ha}\triangleleft g_1g_2\cdots g_n=x^{-1}_{Ha}\triangleleft 1=x^{-1}_{Ha}
$$	
where $g_1,g_2,\cdots, g_n \in G$ by (\ref{ters1}), (\ref{aa1}) and (\ref{ters3}).
\end{proof}

\begin{remark}\label{rem:relators-automatic}
Since the maps $\theta_{x_{Ha}}$ are defined on the elements of $G$, and not on words in a generating set, the identities of Lemmas~\ref{cv1} and~\ref{cvv1} are automatic: they only express that $\theta_{x_{Ha}}(r)=\theta_{x_{Ha}}(1)=1$ and $x_{Ha}\triangleleft r=x_{Ha}$ when a relator $r$ is written as a product $g_1\cdots g_n$. They become genuine conditions when the output maps are prescribed on a generating set only, as in Subsection~\ref{sec:coset-permutation-ZS}; see Corollary~\ref{cor:coset-rewrite} and Remark~\ref{compcoh}.
\end{remark}

We now extend $\triangleleft$ to words. Let $W$ be the free monoid on $X\cup X^{-1}$. For $z\in X\cup X^{-1}$ and $g\in G$, the letter $z\triangleleft g\in X\cup X^{-1}$ is given by \eqref{coset1} and \eqref{coset8}; note that $z\triangleleft g$ has the same sign as $z$. For a word $w=z_1z_2\cdots z_n\in W$ and $g\in G$ put $g_n=g$ and $g_{i}=\theta_{z_{i+1}\cdots z_n}(g)$ for $0\le i<n$, and define
\begin{equation}\label{word-action}
w\triangleleft g=(z_1\triangleleft g_1)(z_2\triangleleft g_2)\cdots(z_n\triangleleft g_n)\in W,
\qquad 1\triangleleft g=1 .
\end{equation}
Thus the letters of $w$ are processed from the right, and each letter is acted on by the element produced by the part of the word to its right.

\begin{lemma}\label{lem:words}
For all $u,v,w\in W$ and $g,g_1,g_2\in G$:
\begin{enumerate}[label=\textnormal{(\roman*)}]
\item $(uv)\triangleright g=u\triangleright(v\triangleright g)$, $1\triangleright g=g$ and $w\triangleright 1=1$;
\item $(uv)\triangleleft g=\bigl(u\triangleleft(v\triangleright g)\bigr)(v\triangleleft g)$ and $w\triangleleft 1=w$;
\item $w\triangleright(g_1g_2)=(w\triangleright g_1)\bigl((w\triangleleft g_1)\triangleright g_2\bigr)$;
\item $(w\triangleleft g_1)\triangleleft g_2=w\triangleleft(g_1g_2)$;
\item if $w'$ is obtained from $w$ by inserting a subword $zz^{-1}$ $(z\in X\cup X^{-1})$, then $w'\triangleright g=w\triangleright g$, and $w'\triangleleft g$ is obtained from $w\triangleleft g$ by inserting a subword of the form $z'z'^{-1}$ at the same place.
\end{enumerate}
\end{lemma}

\begin{proof}
(i) This is \eqref{xx} together with \eqref{coset6} and \eqref{ters55}.

(ii) The first identity follows from \eqref{word-action}, because the elements $g_i$ attached to the letters of $u$ in $uv$ are those attached to them in $u$ with $g$ replaced by $v\triangleright g$. For the second one, $\theta_{z_{i+1}\cdots z_n}(1)=1$ by (i), and $z\triangleleft1=z$ by \eqref{coset6} and \eqref{ters3}.

(iii) We use induction on the length $n$ of $w$. For $n=0$ both sides equal $g_1g_2$. For $n=1$ the identity is \eqref{coset4} if $w\in X$ and \eqref{ters1} if $w\in X^{-1}$. Let $n\ge2$ and write $w=zu$ with $z\in X\cup X^{-1}$. Put $a=u\triangleright g_1$ and $b=(u\triangleleft g_1)\triangleright g_2$. By the induction hypothesis $u\triangleright(g_1g_2)=ab$, and by the case $n=1$,
\[
w\triangleright(g_1g_2)=\theta_z(ab)=\theta_z(a)\,\theta_{z\triangleleft a}(b).
\]
Here $\theta_z(a)=w\triangleright g_1$, and by (ii) $w\triangleleft g_1=(z\triangleleft a)(u\triangleleft g_1)$, so that $(w\triangleleft g_1)\triangleright g_2=\theta_{z\triangleleft a}(b)$ by (i). This proves (iii).

(iv) Again we use induction on $n$. For $n=0$ there is nothing to prove, and for $n=1$ the identity is \eqref{coset2} if $w\in X$ and \eqref{aa1} if $w\in X^{-1}$. Let $n\ge2$, $w=zu$, and let $a,b$ be as in the proof of (iii). By (ii), $w\triangleleft g_1=(z\triangleleft a)(u\triangleleft g_1)$, and applying (ii) once more,
\[
(w\triangleleft g_1)\triangleleft g_2
=\bigl((z\triangleleft a)\triangleleft b\bigr)\bigl((u\triangleleft g_1)\triangleleft g_2\bigr)
=\bigl(z\triangleleft ab\bigr)\bigl(u\triangleleft g_1g_2\bigr),
\]
by the case $n=1$ and the induction hypothesis. Since $ab=u\triangleright(g_1g_2)$ by (iii), the right-hand side is $w\triangleleft(g_1g_2)$ by (ii).

(v) Let $w=uv$ and $w'=uzz^{-1}v$, and put $h=v\triangleright g$. Since $\theta_{zz^{-1}}$ is the identity, (i) gives $w'\triangleright g=w\triangleright g$, and (ii) gives
\[
w'\triangleleft g=\bigl(u\triangleleft(v\triangleright g)\bigr)\bigl((zz^{-1})\triangleleft h\bigr)(v\triangleleft g).
\]
It remains to see that $(zz^{-1})\triangleleft h$ has the form $z'z'^{-1}$. If $z=x_{Ha}$, then by (ii) and \eqref{coset8},
\[
(x_{Ha}x_{Ha}^{-1})\triangleleft h=\bigl(x_{Ha}\triangleleft\theta_{x_{Ha}^{-1}}(h)\bigr)\bigl(x_{Ha}^{-1}\triangleleft h\bigr)
=\bigl(x_{Ha}\triangleleft\theta_{x_{Ha}^{-1}}(h)\bigr)\bigl(x_{Ha}\triangleleft\theta_{x_{Ha}^{-1}}(h)\bigr)^{-1}.
\]
If $z=x_{Ha}^{-1}$, then by (ii), \eqref{coset8} and Lemma~\ref{cv1},
\[
(x_{Ha}^{-1}x_{Ha})\triangleleft h=\bigl(x_{Ha}^{-1}\triangleleft\theta_{x_{Ha}}(h)\bigr)\bigl(x_{Ha}\triangleleft h\bigr)
=\bigl(x_{Ha}\triangleleft h\bigr)^{-1}\bigl(x_{Ha}\triangleleft h\bigr).
\]
\end{proof}

By Lemma~\ref{lem:words}(v), freely equal words $w$ give freely equal words $w\triangleleft g$. Hence \eqref{word-action} induces a well-defined map $\triangleleft\colon F(X)\times G\to F(X)$, which preserves the length of reduced words.

Consider the relative group presentation
\begin{equation}\label{pre1}
\mathcal P
=
\langle X,\, G
\mid
x_{Ha} g = (x_{Ha}\triangleright g)\,(x_{Ha}\triangleleft g)
\; (a,g \in G,\; x_{Ha}\in X)
\rangle,
\end{equation}
where the operations $\triangleright$ and $\triangleleft$ are defined
in (\ref{coset1}), (\ref{coset3}), (\ref{coset4}), (\ref{coset7}) and (\ref{coset8}). Let $M$ be the group defined by the relative presentation $\mathcal P$ in \eqref{pre1}; equivalently,
\begin{equation}\label{ters56}
M
=
F(X) * G
\big/
\big\langle\!\big\langle
x_{Ha} g (x_{Ha}\triangleleft g)^{-1}\, (x_{Ha}\triangleright g)^{-1}
\; (a,g \in G,\; x_{Ha}\in X)
\big\rangle\!\big\rangle ,
\end{equation}
where $\langle\!\langle \cdot \rangle\!\rangle$ denotes the normal closure in
the free product $F(X) * G$. We can now establish several lemmas describing the basic properties of the group $M$.
\begin{lemma}\label{lemma-inverse-rewrite}
For each $g \in G$ and $x_{Ha}\in X$, one has
\begin{equation}\label{inverse-rewrite}
x_{Ha}^{-1} g
=
\theta_{x_{Ha}^{-1}}(g)\,
x_{Ha\,\theta_{x_{Ha}^{-1}}(g)}^{-1}.
\end{equation}
\end{lemma}
\begin{proof}
Consider the group $M$ defined by the presentation $\mathcal P$ by (\ref{pre1}).
By definition of $\mathcal P$, for each $g' \in G$ and $x_{Ha}\in X$ we have
$
x_{Ha} g' = \theta_{x_{Ha}}(g')\, x_{Hag'}.
$
Multiplying both sides on the left by $x_{Ha}^{-1}$, we obtain
$
x_{Ha}^{-1}\theta_{x_{Ha}}(g') = g'\, x_{Hag'}^{-1}.
$
Now replace $g'$ by $\theta_{x_{Ha}^{-1}}(g)$ for an arbitrary $g \in G$.
This yields
\[
x_{Ha}^{-1}\theta_{x_{Ha}}\!\big(\theta_{x_{Ha}^{-1}}(g)\big)
=
\theta_{x_{Ha}^{-1}}(g)\,
x_{Ha\,\theta_{x_{Ha}^{-1}}(g)}^{-1}.
\]
Therefore,
\[
x_{Ha}^{-1} g
=
\theta_{x_{Ha}^{-1}}(g)\,
x_{Ha\,\theta_{x_{Ha}^{-1}}(g)}^{-1},
\]
as required. Note that $x_{Ha}^{-1} g=\theta_{x_{Ha}^{-1}}(g)\,(x_{Ha}^{-1}\triangleleft g)$ by~\eqref{coset8}.
\end{proof}

\begin{lemma}\label{lemma-inverse-rewrite-2}
For every $w\in F(X)$ and $g\in G$, one has
\[
w\,g=(w\triangleright g)\,(w\triangleleft g)\qquad\text{in }M.
\]
\end{lemma}
\begin{proof}
For $w\in X$ this is a defining relation of \eqref{pre1}, and for $w\in X^{-1}$ it is \eqref{inverse-rewrite}, since $x_{Ha}^{-1}\triangleleft g=x^{-1}_{Ha\,\theta_{x_{Ha}^{-1}}(g)}$ by \eqref{coset8}. If $w=zu$ with $z\in X\cup X^{-1}$ and the claim holds for $u$, then
\[
w\,g=z\,(u\triangleright g)\,(u\triangleleft g)=\bigl(z\triangleright(u\triangleright g)\bigr)\bigl(z\triangleleft(u\triangleright g)\bigr)(u\triangleleft g)=(w\triangleright g)(w\triangleleft g)
\]
by Lemma~\ref{lem:words}(i) and (ii). Induction on the length of a word representing $w$ completes the proof.
\end{proof}

We can now state the basic structural result of this paper.
\begin{theorem}\label{main-theorem}
Let $M$ be the group defined in \eqref{ters56}.
Then the operations $\triangleright$ and $\triangleleft$ defined in
\eqref{coset1}, \eqref{coset4}, \eqref{coset7}, and \eqref{coset8}
extend uniquely to maps
\[
\triangleright \colon F(X)\times G \to G,
\qquad
\triangleleft \colon F(X)\times G \to F(X),
\]
which satisfy the matched-pair axioms \eqref{zapax1}--\eqref{zapax6}.
In particular, these actions determine a well-defined external
Zappa--Sz\'ep product
\[
G \bowtie F(X),
\]
and the group $M$ admits a Zappa--Sz\'ep decomposition
\[
M \cong G \bowtie F(X).
\]
Moreover, every element of $M$ can be written uniquely in the normal form
$m=g\,w$ with $g\in G$ and $w\in F(X)$.
\end{theorem}
\begin{proof}
By \eqref{left-action}, Lemma~\ref{lem:words} and the remark following it, $\triangleright$ and $\triangleleft$ are well-defined maps $F(X)\times G\to G$ and $F(X)\times G\to F(X)$. Parts (iv), (iii), (i) and (ii) of Lemma~\ref{lem:words} are the axioms \eqref{zapax1}, \eqref{zapax2}, \eqref{zapax3} and \eqref{zapax4}, respectively, and \eqref{zapax5}, \eqref{zapax6} follow from (i), (ii) and \eqref{word-action}. Hence $(G,F(X))$ is a matched pair, and the external Zappa--Sz\'ep product $Z:=G\bowtie F(X)$ is a group with multiplication \eqref{mul}.

The extension is unique. Indeed, \eqref{zapax3} and \eqref{zapax4} determine both maps on all words from their values on letters. On $X$ these values are prescribed. On $X^{-1}$ they are forced as well: \eqref{zapax3} and \eqref{zapax6} applied to $x_{Ha}x_{Ha}^{-1}=1$ give $x_{Ha}^{-1}\triangleright g=\theta_{x_{Ha}}^{-1}(g)$, and \eqref{zapax4} and \eqref{zapax5} give $1=(x_{Ha}x_{Ha}^{-1})\triangleleft g=\bigl(x_{Ha}\triangleleft\theta_{x_{Ha}}^{-1}(g)\bigr)\bigl(x_{Ha}^{-1}\triangleleft g\bigr)$, which is \eqref{coset8}.

Define a map on generators
\[
\Phi \colon X\cup G \longrightarrow Z,
\qquad
\Phi(x_{Ha})=(1,x_{Ha}), \quad \Phi(g)=(g,1),
\]
and extend it to a homomorphism $\widetilde{\Phi}\colon F(X)*G \to Z$.
For $x_{Ha}\in X$ and $g\in G$, we compute in $Z$:
\[
\widetilde{\Phi}(x_{Ha})\,\widetilde{\Phi}(g)
=
(1,x_{Ha})(g,1)
=
(x_{Ha}\triangleright g,\; x_{Ha}\triangleleft g)
=
\widetilde{\Phi}(x_{Ha}\triangleright g)\,
\widetilde{\Phi}(x_{Ha}\triangleleft g)
\]
by (\ref{mul}). Hence each defining relator of \eqref{ters56} maps to the identity in $Z$, and $\widetilde{\Phi}$ induces a homomorphism $\varphi\colon M\to Z$.

Conversely, define $\psi\colon Z\to M$ by $\psi(g,w)=gw$. By Lemma~\ref{lemma-inverse-rewrite-2}, for $(g,w),(h,v)\in Z$ we have
\[
\psi\bigl((g,w)(h,v)\bigr)
=
g(w\triangleright h)(w\triangleleft h)v
=
gwhv
=
\psi(g,w)\psi(h,v),
\]
so $\psi$ is a homomorphism. The compositions $\psi\circ\varphi$ and $\varphi\circ\psi$ are the identity on the generating sets of $M$ and $Z$, respectively. Therefore $\varphi$ is an isomorphism, $M\cong G\bowtie F(X)$, and since every element of $Z$ is uniquely a pair $(g,w)$, every element of $M$ has a unique normal form $g\,w$.
\end{proof}

\begin{example}[Bijective but non-automorphic $\theta$]\label{ex:non-automorphic}
Let
$
G = C_n * C_m = \langle s,t \mid s^{n}=1,\ t^{m}=1\rangle,
$
where $n$ is even and $m>2$.
Define an epimorphism
\[
\varphi \colon G \twoheadrightarrow \mathbb Z_2
\quad\text{by}\quad
\varphi(s)=1,\quad \varphi(t)=0,
\]
and let $H=\ker\varphi$. Then $[G:H]=2$ and the set of right cosets is
$
T=\{H,\ Hs\}.
$
Let
$
X=\{x_0,x_1\},
\:\:
x_0=x_H,\:\: x_1=x_{Hs}.
$
The induced right coset action $\triangleleft\colon X\times G\to X$ is
\[
x_i \triangleleft g = x_{\,i+\varphi(g)\,(\mathrm{mod}\ 2)}.
\]
In particular,
$
x_0\triangleleft s=x_1,\:\: x_1\triangleleft s=x_0,
\:\:
x_i\triangleleft t=x_i \:\: (i=0,1).
$
Next, define maps $\theta_{x_0},\theta_{x_1}\colon G\to G$ on generators by
\[
\theta_{x_0}(s)=s,\quad \theta_{x_1}(s)=s,
\quad
\theta_{x_0}(t)=t,\quad \theta_{x_1}(t)=t^{-1},
\]
and extend them to all of $G$ using the cocycle rule
$
\theta_x(g_1g_2)=\theta_x(g_1)\,
\theta_{\,x\triangleleft g_1}(g_2),
\:\:
(x\in X,\ g_1,g_2\in G).
$
Define
$
x\triangleright g:=\theta_x(g)
$
for each $x\in X$ and $g\in G$.

The defining relators of $G$ are preserved in the sense of Lemma~\ref{cv1}.
Indeed, since $\theta_{x_0}(s)=\theta_{x_1}(s)=s$, we have
$
\theta_{x}(s^{n})=s^{n}=1 \quad (x\in X),
$
and since $x\triangleleft t=x$, we get
$
\theta_{x_0}(t^{m})=t^{m}=1,\quad
\theta_{x_1}(t^{m})=(t^{-1})^{m}=1.
$

Moreover, $\theta_{x_0}$ and $\theta_{x_1}$ are bijections but not group
homomorphisms. For instance,
\[
\theta_{x_0}(st)
=\theta_{x_0}(s)\,\theta_{x_0\triangleleft s}(t)
=s\,\theta_{x_1}(t)
=s\,t^{-1}
\neq
s\,t
=\theta_{x_0}(s)\theta_{x_0}(t),
\]
where the inequality uses $m>2$ (so $t\neq t^{-1}$). Hence $\theta_{x_0}$ is not an
automorphism of $G$ (and similarly for $\theta_{x_1}$).

Each $\theta_x$ is a bijection of $G$. Indeed, every element of $G$ has a unique reduced form $s^{a_1}t^{b_1}s^{a_2}t^{b_2}\cdots$, a product of alternating syllables $s^{a_\ell}$ $(0<a_\ell<n)$ and $t^{b_\ell}$ $(0<b_\ell<m)$, where the first or the last syllable may be missing. By the cocycle rule, $\theta_x$ acts syllable by syllable: it fixes every syllable $s^{a_\ell}$, and it sends a syllable $t^{b_\ell}$ to $t^{b_\ell}$ or to $t^{-b_\ell}$ according as the state reached before this syllable is $x_0$ or $x_1$. This state depends only on $x$ and on the parity of the sum of the exponents $a_k$ of the preceding $s$-syllables, which is well defined because $n$ is even. Since $t^{-b_\ell}\neq1$, the image is again a reduced form, with the same $s$-syllables and hence the same states. Applying $\theta_x$ twice therefore gives the identity, so $\theta_x^2=\mathrm{id}$ and $\theta_x$ is bijective. Note that we also have $\theta_{x_0}^{-1}(s)=s$,
$\theta_{x_1}^{-1}(s)=s$,
$\theta_{x_0}^{-1}(t)=t$ and $
\theta_{x_1}^{-1}(t)=t^{-1}.
$

The mixed relations of the coset-based presentation~\eqref{pre1} become
\[
x_0 s = s x_1,\qquad x_1 s = s x_0,
\qquad
x_0 t = t x_0,\qquad x_1 t = t^{-1} x_1.
\]
Therefore, the relative presentation is
\[
\Big\langle
s,t,\ x_0,x_1
\ \Big|\ 
s^{n}=1,\ t^{m}=1,\
x_0s=sx_1,\ x_1s=sx_0,\
x_0t=tx_0,\ x_1t=t^{-1}x_1
\Big\rangle.
\]
which yields a coset-based
Zappa--Sz\'ep decomposition
$
M \cong G \bowtie F(x_0,x_1).
$
\end{example}

\begin{remark}\label{rem:non-homomorphic}
We note that the theory developed in this section does not require 
$\theta_{x_{Ha}}$ to be a group homomorphism. The cocycle rule \eqref{coset4} 
is sufficient to establish the matched-pair axioms and the Zappa--Sz\'ep 
decomposition. The assumption that $\theta_{x_{Ha}}$ is bijective is needed 
to define $\theta_{x_{Ha}^{-1}}$; it is in fact necessary, since in any Zappa--Sz\'ep 
product $G\bowtie F(X)$ each map $g\mapsto x\triangleright g$ is a bijection of $G$, 
and it makes the associated Mealy automaton invertible. It does not impose 
any homomorphism condition. Example~\ref{ex:non-automorphic} illustrates 
this point: the maps $\theta_{x_0}$ and $\theta_{x_1}$ are bijections but 
not group homomorphisms, yet the construction yields a well-defined 
Zappa--Sz\'ep product. If one assumes in addition that $\theta_{x_{Ha}}$ 
is a homomorphism, then the construction specializes to the automorphic case, 
but the general theory covers the non-automorphic case as well.
\end{remark}

We now show that the cocycle rule \eqref{coset4} admits a complete description in terms of a single map $\kappa\colon G\to G$. This description classifies all admissible output families, makes it possible to count them, and is the key to computing the covering group in Section~3 (Theorem~\ref{prop:cov-action}).

\begin{theorem}[Classification of admissible output families]\label{thm:classification}
Let $G$ be a group, $H\le G$, and let $T$ be a right transversal of $H$ in $G$ with $1\in T$. Let $\theta=(\theta_{x_{Ha}})_{x_{Ha}\in X}$ be a family of maps $G\to G$ and put $\kappa:=\theta_{x_H}$.
\begin{enumerate}[label=\textnormal{(\alph*)}]
\item If $\theta$ satisfies the cocycle rule \eqref{coset4}, then $\kappa(1)=1$,
\begin{equation}\label{class1}
\kappa(hg)=\kappa(h)\kappa(g)\qquad(h\in H,\ g\in G),
\end{equation}
and
\begin{equation}\label{class2}
\theta_{x_{Ha}}(g)=\kappa(a)^{-1}\kappa(ag)\qquad(a,g\in G).
\end{equation}
In particular, $\rho:=\kappa|_H\colon H\to G$ is a group homomorphism.
\item Conversely, if $\kappa\colon G\to G$ satisfies \eqref{class1}, then \eqref{class2} defines a family $\theta$ satisfying \eqref{coset4}, and $\theta_{x_H}=\kappa$.
\item The following are equivalent: \textnormal{(i)} every $\theta_{x_{Ha}}$ is bijective; \textnormal{(ii)} $\kappa$ is bijective; \textnormal{(iii)} $\rho$ is injective and $\kappa(T)$ is a right transversal of $\rho(H)$ in $G$, that is, the sets $\rho(H)\kappa(t)$, $t\in T$, are pairwise disjoint and cover $G$.
\item If $G$ is finite and $m=[G:H]$, the number of families $\theta$ satisfying \eqref{coset4} with all $\theta_{x_{Ha}}$ bijective equals
\[
|\mathrm{Inj}(H,G)|\cdot (m-1)!\cdot |H|^{\,m-1},
\]
where $\mathrm{Inj}(H,G)$ denotes the set of injective homomorphisms $H\to G$.
\end{enumerate}
\end{theorem}
\begin{proof}
(a) Consider \eqref{coset4} for the state $x_H=x_{H1}$ and take $g_1=h\in H$. Since $Hh=H$, we have $x_{Hh}=x_H$, and so $\kappa(hg)=\kappa(h)\theta_{x_H}(g)=\kappa(h)\kappa(g)$. We also have $\kappa(1)=1$ by \eqref{coset6}. Now take $g_1=a$ and $g_2=g$ in \eqref{coset4} for the same state $x_H$. Then we get $\kappa(ag)=\kappa(a)\theta_{x_{Ha}}(g)$, which is \eqref{class2}. If we take $h,h'\in H$ in \eqref{class1}, we see that $\rho$ is a group homomorphism.

(b) First we show that the right-hand side of \eqref{class2} does not depend on the representative of the coset $Ha$. Let $a'=ha$ with $h\in H$. Then by \eqref{class1} we have
\[
\kappa(a')^{-1}\kappa(a'g)=\kappa(a)^{-1}\kappa(h)^{-1}\kappa(h)\kappa(ag)=\kappa(a)^{-1}\kappa(ag).
\]
Now let $a,g_1,g_2\in G$. Using the representative $ag_1$ for the coset $Hag_1$, we get
\[
\theta_{x_{Ha}}(g_1)\,\theta_{x_{Hag_1}}(g_2)
=\kappa(a)^{-1}\kappa(ag_1)\cdot \kappa(ag_1)^{-1}\kappa(ag_1g_2)
=\theta_{x_{Ha}}(g_1g_2),
\]
that is, \eqref{coset4} holds. Finally $\theta_{x_H}(g)=\kappa(1)^{-1}\kappa(g)=\kappa(g)$.

(c) By \eqref{class2} we have $\theta_{x_{Ha}}=L_{\kappa(a)^{-1}}\circ \kappa\circ L_a$, where $L_u$ denotes the left multiplication by $u$. Since each $L_u$ is a bijection of $G$, $\theta_{x_{Ha}}$ is bijective if and only if $\kappa$ is bijective, and this gives (i)$\Leftrightarrow$(ii). Next, by \eqref{class1} we have $\kappa(Ht)=\rho(H)\kappa(t)$ for $t\in T$, and $G=\bigsqcup_{t\in T}Ht$. Hence $\kappa$ is injective if and only if $\rho$ is injective and the sets $\rho(H)\kappa(t)$ are pairwise disjoint, and $\kappa$ is surjective if and only if these sets cover $G$. This gives (ii)$\Leftrightarrow$(iii).

(d) By (a)--(c), the families in question correspond bijectively to the maps $\kappa$ satisfying \eqref{class1} and the condition (iii). Such a $\kappa$ is determined by $\rho$ and by the values $\kappa(t)$ for $t\in T\setminus\{1\}$. Fix $\rho\in\mathrm{Inj}(H,G)$. Since $G$ is finite, we have $[G:\rho(H)]=m$, and (iii) says that the $m-1$ elements $\kappa(t)$, $t\in T\setminus\{1\}$, lie in the $m-1$ nontrivial right cosets of $\rho(H)$, one in each coset. We can assign the cosets to the elements of $T\setminus\{1\}$ in $(m-1)!$ ways, and in each coset we have $|\rho(H)|=|H|$ choices for the element. Conversely, every such choice defines, by $\kappa(ht)=\rho(h)\kappa(t)$ for $h\in H$, $t\in T$ (with $\kappa(1)=1$), a map $\kappa$ satisfying \eqref{class1} and (iii). Hence we get $(m-1)!\,|H|^{m-1}$ maps $\kappa$ for a fixed $\rho$. Finally, $\rho=\kappa|_H$ is determined by $\kappa$, so maps $\kappa$ with different restrictions $\rho$ are different. Summing over all $\rho\in\mathrm{Inj}(H,G)$, we obtain $|\mathrm{Inj}(H,G)|\cdot(m-1)!\cdot|H|^{m-1}$ families.
\end{proof}

\begin{remark}[Relation to virtual endomorphisms]\label{rem:virtual}
By Theorem~\ref{thm:classification}(a), $\rho=\kappa|_H\colon H\to G$ is a homomorphism defined on a subgroup of finite index, that is, a virtual endomorphism of $G$ in the sense of \cite[Definition~2.5.1]{Nekrashevych}. For a self-similar action that is transitive on the alphabet, the associated virtual endomorphism is $g\mapsto g|_x$ on the stabiliser of a letter $x$ \cite[Section~2.5.2]{Nekrashevych}, and the action is recovered from it, up to conjugacy, by \cite[Proposition~2.5.10 and Corollary~2.5.11]{Nekrashevych}: if $\{g_i\}$ is a coset transversal of the domain and $\{h_i\}$ is an arbitrary sequence of elements, then the restriction at the $i$-th letter is given by an explicit formula in terms of the virtual endomorphism, the $g_i$ and the $h_i$.

Let us compare this with our construction. Put $y_{Ha}=x_{Ha}^{-1}$ and use the left cosets $a^{-1}H$. Then the relation $x_{Ha}\,g=\theta_{x_{Ha}}(g)\,x_{Hag}$ of \eqref{pre1} becomes $g\,y_{Ha}=y_{Hag^{-1}}\,\theta_{x_{Ha}}(g^{-1})^{-1}$, which has the shape $g\cdot x_i=x_j\cdot(\,\cdot\,)$ of the cited formula. Let $t_i$ be the representatives of the right cosets, let $g_i=t_i^{-1}$ be the representatives of the left cosets $g_iH$, and put $h_i=\kappa(t_i)$. A direct computation from \eqref{class1}--\eqref{class2} shows that the restriction in these coordinates is $h_j^{-1}\,\rho(g_j^{-1}gg_i)\,h_i$, where $gg_i\in g_jH$, and this is formula~(2.5) in \cite[Proposition~2.5.10]{Nekrashevych}. Thus, after passing to inverses and left cosets, parts (a) and (b) of Theorem~\ref{thm:classification} are a restatement of the cited proposition, where $\kappa$ packages the virtual endomorphism $\rho$ and the sequence $(h_i)$ into one map. What we add is the following. Part (c) says exactly when the output maps $\theta_{x_{Ha}}$ are bijections of $G$; this is the condition needed for the Mealy automaton with alphabet $G$. The relation between reversible automata and virtual endomorphisms that are injective with image of finite index, that is, elements of the abstract commensurator, goes back to \cite{MNS} (see also \cite[Section~1.10]{Nekrashevych}); part (c) refines this by giving the exact condition on the transversal data $\kappa(T)$. Part (d) counts the resulting families. The covering group of Section~3 is also new.
\end{remark}

\begin{remark}\label{rem:const-aut}
Suppose $\theta_{x_{Ha}}=\psi$ for a fixed $\psi\in\mathrm{Aut}(G)$ and for all $a$. Then $\kappa=\psi$, and \eqref{class2} gives back $\theta_{x_{Ha}}=\psi$. This is the situation of Example~\ref{ex:dihedral-2n} below. On the other hand, a general $\kappa$ satisfying \eqref{class1} gives state--dependent output maps which are not homomorphisms.
\end{remark}

\begin{corollary}[Dichotomy]\label{cor:dichotomy}
Let $\theta$ be a family satisfying the cocycle rule \eqref{coset4}. If some $\theta_{x_{Ha}}$ is a homomorphism, then $\theta_{x_{Hb}}=\theta_{x_{Ha}}$ for every $b\in G$; in particular all output maps are equal to one map $\psi\colon G\to G$, which is an automorphism when it is bijective. Consequently, for a finite group $G$ and a subgroup $H\le G$, among the bijective families there are exactly $|\mathrm{Aut}(G)|$ whose output maps are homomorphisms (the constant families $\theta_{x_{Ha}}=\psi$, $\psi\in\mathrm{Aut}(G)$), and in each of the remaining families no output map is a homomorphism.
\end{corollary}
\begin{proof}
Suppose that $\theta_{x_{Ha}}$ is a homomorphism. For $g_1,g_2\in G$ we have by \eqref{coset4}
\[
\theta_{x_{Ha}}(g_1)\,\theta_{x_{Hag_1}}(g_2)=\theta_{x_{Ha}}(g_1g_2)=\theta_{x_{Ha}}(g_1)\,\theta_{x_{Ha}}(g_2),
\]
hence $\theta_{x_{Hag_1}}(g_2)=\theta_{x_{Ha}}(g_2)$ for all $g_1,g_2\in G$. Since $g_1$ runs through $G$, the coset $Hag_1$ runs through all right cosets, and so every output map is equal to $\theta_{x_{Ha}}$. In particular $\kappa=\theta_{x_H}=\psi$ is the common map. Conversely, for each $\psi\in\mathrm{Aut}(G)$ the constant family satisfies \eqref{class1} and is bijective. So we have $|\mathrm{Aut}(G)|$ distinct families of this kind, and by the first part every other family has no homomorphic output map.
\end{proof}

\begin{example}[A non-automorphic family on a finite group]\label{ex:Z6}
Let $G=\mathbb Z_6$, $H=\{0,3\}$, so that $m=3$, and let $T=\{0,1,2\}$. Define $\kappa\colon G\to G$ by
\[
\kappa(0)=0,\ \kappa(1)=1,\ \kappa(2)=5,\ \kappa(3)=3,\ \kappa(4)=4,\ \kappa(5)=2,
\]
that is, $\rho(3)=3$ and $\kappa(h+t)=\rho(h)+\kappa(t)$ for $h\in H$, $t\in T$. Then $\kappa$ satisfies \eqref{class1} and is bijective, but it is not a homomorphism, since $\kappa(1)+\kappa(1)=2\neq5=\kappa(2)$. By \eqref{class2} in additive notation, $\theta_{x_a}(g)=\kappa(a+g)-\kappa(a)$. Listing the values for $g=0,\dots,5$, we get
\[
\theta_{x_0}=(0,1,5,3,4,2),\quad
\theta_{x_1}=(0,4,2,3,1,5),\quad
\theta_{x_2}=(0,4,5,3,1,2).
\]
These three maps are bijections of $\mathbb Z_6$, they are pairwise distinct, and none of them is an automorphism of $\mathbb Z_6$. The cocycle rule \eqref{coset4} holds by Theorem~\ref{thm:classification}(b). Here $|\mathrm{Inj}(H,G)|=1$, $m=3$ and $|H|=2$, so there are exactly $1\cdot 2!\cdot 2^2=8$ admissible bijective families on $(\mathbb Z_6,\{0,3\})$. Of these, $|\mathrm{Aut}(\mathbb Z_6)|=2$ are constant automorphic families, and the remaining $6$ (including the one above) have no homomorphic output map, in accordance with Corollary~\ref{cor:dichotomy}. For the pairs $(\mathbb Z_4,\mathbb Z_2)$, $(\mathbb Z_6,\mathbb Z_2)$, $(S_3,C_2)$ and $(D_4,C_2)$ the formula of Theorem~\ref{thm:classification}(d) gives $2$, $8$, $24$ and $240$ bijective families, respectively.
\end{example}

\begin{remark}\label{rem:automorphic-change}
Let $f\in\mathrm{Aut}(G)$ and consider the subgroup $f(H)$ instead of $H$. The right cosets of $f(H)$ are the sets $f(H)a=f(Hf^{-1}(a))$. Let $\theta=(\theta_{x_{Hb}})$ be an admissible family for $(G,H)$. Define the states $x^f_{f(H)a}$ and the maps
\[
x^f_{f(H)a}\triangleleft g=x^f_{f(H)ag},\qquad
\theta^f_{x^f_{f(H)a}}(g)=f\bigl(\theta_{x_{Hf^{-1}(a)}}(f^{-1}(g))\bigr).
\]
Then $\theta^f$ satisfies the cocycle rule \eqref{coset4} for $(G,f(H))$, since $f^{-1}(ag_1)=f^{-1}(a)f^{-1}(g_1)$. Moreover, $x^f_{f(H)a}\mapsto x_{Hf^{-1}(a)}$ and $g\mapsto f^{-1}(g)$ induce an isomorphism between the corresponding Zappa--Sz\'ep products. So replacing $H$ by $f(H)$ means only relabelling the states and conjugating the output maps by $f$; it does not change the isomorphism class of the product.
\end{remark}

\subsection{Output maps prescribed on generators}
\label{sec:coset-permutation-ZS}
In this subsection the output maps are prescribed on a generating set of $G$, and we ask when they define a Zappa--Sz\'ep product. We first treat an arbitrary finite right $G$-set as the set of states, and then the case of cyclic quotients, where the conditions obtained are necessary and sufficient. Rewriting rules of the form $x_iy_j=y_{\alpha(j)}x_{\beta(i)}$, given by fixed permutations $\alpha$ and $\beta$ of the two generating sets, and the conditions they impose on the defining relators were studied in \cite{AtesKarpuzCevik}; in the present setting the second factor is the free group $F(X)$, and the permutation applied to the generators of $G$ depends on the state.

\paragraph{Arbitrary finite $G$-sets.}
The construction above used only two features of the state set $X$: it carries a right action of $G$, and the output maps satisfy the cocycle rule \eqref{coset4}. Hence the construction applies verbatim when the coset space $G/H$ is replaced by an arbitrary finite right $G$-set $\Omega$.

Let $G=\langle Y \mid R\rangle$ with $Y=\{y_1,\dots,y_k\}$, and let $\Omega$ be a finite set with $|\Omega|=n$. Choose permutations $\pi_1,\dots,\pi_k\in\mathrm{Sym}(\Omega)$, and write $\omega\cdot y_j:=\pi_j(\omega)$, extended to words so that $\omega\cdot(uv)=(\omega\cdot u)\cdot v$. We assume that every defining relator $r\in R$ acts trivially on $\Omega$; then $\cdot$ is a right action of $G$ on $\Omega$. (For $\Omega=G/H$ and $\pi_j(Hg)=Hgy_j$ we recover the coset setting.) Introduce symbols
$
X=\{x_\omega\mid \omega\in\Omega\}
$
and, for each $\omega\in\Omega$, choose a permutation $\sigma_\omega\in\mathrm{Sym}(\{1,\dots,k\})$. On the generators we define
\begin{equation}\label{eq:perm-actions}
x_\omega\triangleleft y_j = x_{\omega\cdot y_j}
\quad\text{and}\quad
x_\omega\triangleright y_j = y_{\sigma_\omega(j)} .
\end{equation}
Write $\theta_\omega(y_j):=y_{\sigma_\omega(j)}$. The cocycle rule forces
\[
\theta_\omega(y_j^{-1})=\theta_{\omega\cdot y_j^{-1}}(y_j)^{-1},
\]
because $1=\theta_\omega(y_j^{-1}y_j)=\theta_\omega(y_j^{-1})\,\theta_{\omega\cdot y_j^{-1}}(y_j)$. Hence $\theta_\omega$ extends, by the cocycle rule, to a unique map $F(Y)\to F(Y)$: for a word $z_1\cdots z_s$ with $z_\ell\in Y\cup Y^{-1}$,
\[
\theta_\omega(z_1\cdots z_s)=\theta_\omega(z_1)\,\theta_{\omega\cdot z_1}(z_2)\cdots\theta_{\omega\cdot z_1\cdots z_{s-1}}(z_s).
\]

\begin{remark}[Compatibility conditions] \label{compcoh}
The maps $\theta_\omega$ descend from $F(Y)$ to $G=\langle Y\mid R\rangle$, and hence satisfy the cocycle rule on $G$, if and only if for every $\omega\in\Omega$ and every defining relator $r=z_1\cdots z_s\in R$ ($z_\ell\in Y\cup Y^{-1}$),
\begin{equation}\label{condC}
\theta_\omega(z_1)\,\theta_{\omega\cdot z_1}(z_2)\cdots\theta_{\omega\cdot z_1\cdots z_{s-1}}(z_s)=1\quad\text{in }G.
\tag{C}
\end{equation}
Indeed, \eqref{condC} says that $\theta_\omega(r)=1$ in $G$. If $u$ is any word, then, since $r$ acts trivially on $\Omega$, we get $\theta_\omega(uru^{-1})=\theta_\omega(u)\,\theta_{\omega\cdot u}(r)\,\theta_{\omega\cdot u}(u^{-1})=\theta_\omega(u)\theta_{\omega\cdot u}(u^{-1})=1$, so the normal closure of $R$ is mapped to $1$. The conditions are finite to check once $\pi_j$ and $\sigma_\omega$ are given. In addition we assume that
\begin{equation}\label{condB}
\text{every }\theta_\omega\colon G\to G\text{ is bijective.}
\tag{B}
\end{equation}
Both conditions hold, for instance, if all $\sigma_\omega$ equal one permutation $\delta$ that induces an automorphism of $G$.
\end{remark}

Let us consider the relative group presentation
\begin{equation}\label{preper}
\mathcal P_2
=
\langle X,\, G
\mid
x_{\omega} y_j = (x_{\omega}\triangleright y_j)\,(x_{\omega}\triangleleft y_j)
\; (y_j \in Y,\; x_{\omega}\in X)
\rangle,
\end{equation}
where $\triangleright$ and $\triangleleft$ are defined in \eqref{eq:perm-actions}. The group defined by $\mathcal P_2$ is the quotient
\begin{equation}\label{tersperm}
M_2
=
F(X) * G
\big/
\big\langle\!\big\langle
x_{\omega} y_j (x_{\omega}\triangleleft y_j)^{-1}\, (x_{\omega}\triangleright y_j)^{-1}
\; (y_j \in Y,\; x_{\omega}\in X)
\big\rangle\!\big\rangle ,
\end{equation}
where $\langle\!\langle \cdot \rangle\!\rangle$ denotes the normal closure in the free product $F(X) * G$.

\begin{proposition}
\label{thm:coset-permutation-ZS}
Assume \eqref{condC} and \eqref{condB}. Then the actions \eqref{eq:perm-actions} extend uniquely to maps $\triangleright\colon F(X)\times G\to G$ and $\triangleleft\colon F(X)\times G\to F(X)$ satisfying the matched-pair axioms \eqref{zapax1}--\eqref{zapax6}, and
\[
M_2\;\cong\; G\bowtie F(X).
\]
\end{proposition}

\begin{proof}
By \eqref{condC}, $\theta_\omega$ is a well-defined self-map of $G$ satisfying $\theta_\omega(g_1g_2)=\theta_\omega(g_1)\theta_{\omega\cdot g_1}(g_2)$, and $\omega\mapsto\omega\cdot g$ is a right action. These are exactly the properties \eqref{coset2} and \eqref{coset4}, with $x_{Ha}\triangleleft g=x_{Hag}$ replaced by $x_\omega\triangleleft g=x_{\omega\cdot g}$; together with \eqref{condB}, they are all that was used in the proofs of Lemmas~\ref{cv1}--\ref{lemma-inverse-rewrite-2} and Theorem~\ref{main-theorem}. Hence these results hold for $X=\{x_\omega\}$, and the group $M$ of \eqref{ters56} is isomorphic to $G\bowtie F(X)$. It remains to see that $\mathcal P_2$ defines the same group as the full presentation \eqref{pre1}, that is, that the relations $x_\omega g=\theta_\omega(g)\,x_{\omega\cdot g}$ for all $g\in G$ follow from those with $g\in Y$. For $g=y_j^{-1}$ put $\omega'=\omega\cdot y_j^{-1}$; the relation $x_{\omega'}y_j=\theta_{\omega'}(y_j)\,x_\omega$ gives $x_\omega y_j^{-1}=\theta_{\omega'}(y_j)^{-1}x_{\omega'}=\theta_\omega(y_j^{-1})\,x_{\omega\cdot y_j^{-1}}$. For products $g=g_1g_2$ the relation follows from those for $g_1$ and $g_2$ by the cocycle rule, and induction on word length concludes the proof.
\end{proof}

\begin{remark}[Reduction to coset spaces]\label{rem:orbits}
Since $\omega\cdot g$ lies in the orbit of $\omega$, the cocycle rule only relates states in the same orbit. Hence, if $\Omega=\Omega_1\sqcup\cdots\sqcup\Omega_r$ is the decomposition into $G$-orbits, a family $(\theta_\omega)$ satisfies the cocycle rule if and only if each of its restrictions to the $\Omega_k$ does. Choose $\omega_k\in\Omega_k$ with stabiliser $H_k$; then $\omega_k\cdot a\mapsto H_ka$ identifies $\Omega_k$ with the coset space of $H_k$ as right $G$-sets. By Theorem~\ref{thm:classification}, the admissible families on $\Omega$ therefore correspond to $r$-tuples $(\kappa_1,\dots,\kappa_r)$ of maps $G\to G$ with $\kappa_k(hg)=\kappa_k(h)\kappa_k(g)$ $(h\in H_k,\ g\in G)$, via $\theta_{\omega_k\cdot a}(g)=\kappa_k(a)^{-1}\kappa_k(ag)$, and all $\theta_\omega$ are bijective if and only if all $\kappa_k$ are. Thus the passage to arbitrary $G$-sets does not lead beyond the coset construction; its use is that it allows several orbits to be treated at once and the output maps to be prescribed on generators, as in Remark~\ref{compcoh}.
\end{remark}

\begin{example}[A non-transitive $G$-set]\label{ex:coxeter-coset-perm-unified}
Let $W$ be the Coxeter group of type $A_3$,
\[
W=\big\langle s_1,s_2,s_3 \ \big|\ s_1^2=s_2^2=s_3^2=1,\ (s_1s_2)^3=(s_2s_3)^3=1,\ (s_1s_3)^2=1 \big\rangle ,
\]
so that $G=W$ and $Y=\{s_1,s_2,s_3\}$ in the notation above. Let $\Omega=\mathbb Z_5$, with the right action $i\cdot s_j=-i$ $(j=1,2,3)$. This is the action $i\cdot g=\epsilon(g)\,i$ induced by the sign character $\epsilon\colon W\to\mathbb Z_5^{\times}$, $\epsilon(s_j)=-1$; every Coxeter relator has even length and therefore acts trivially. The action is not transitive: its orbits are $\{0\}$, $\{1,4\}$ and $\{2,3\}$, so $\Omega$ is not of the form $W/H'$; by Remark~\ref{rem:orbits}, the family below consists of three coset constructions, one for each orbit.

For the outputs, let $\delta$ be the diagram automorphism of $A_3$ given by $s_1\leftrightarrow s_3$, $s_2\mapsto s_2$, and put $\theta_{x_i}=\delta$ for all $i\in\mathbb Z_5$. Since $\delta$ induces an automorphism of $W$, conditions \eqref{condC} and \eqref{condB} hold (Remark~\ref{compcoh}). The mixed relations are
\[
x_is_1=s_3\,x_{-i},\qquad x_is_2=s_2\,x_{-i},\qquad x_is_3=s_1\,x_{-i}\qquad(i\in\mathbb Z_5),
\]
and Proposition~\ref{thm:coset-permutation-ZS} gives $M\cong W\bowtie F(x_0,x_1,x_2,x_3,x_4)$.
\end{example}

\paragraph{Cyclic quotients.}
We now illustrate the general construction 
of Section~\ref{sec:coset-based-construction} in the case where the subgroup 
$H$ is the kernel of a surjective homomorphism $\varphi: G \to \mathbb{Z}_n$. 
This is the setting in which the construction of this paper was first considered (see the Acknowledgements). 
This choice is motivated by the fact that it provides a systematic way to 
produce finite-state Mealy automata from finitely presented groups in which 
the exponent sum of every defining relator is divisible by $n$ (see 
Corollary~\ref{cor:coset-rewrite}(i)), and it allows us to encode the mutual actions in terms of permutations of the 
generating set $Y$. The resulting presentations depend on the target group $\mathbb{Z}_n$ and on 
the permutations $\alpha_i$ introduced below; different choices yield different 
Zappa--Sz\'ep products. We focus on this setting because it leads to explicit 
computations and connects the abstract construction with concrete examples.

Let $G$ be the group with presentation $\langle Y \mid R\rangle$, where $Y=\{y_1,y_2,\dots,y_k\}$. Let $F(Y)$ be the free group on the set $Y$
and let
$
\pi \colon F(Y) \twoheadrightarrow G
$
be the canonical quotient homomorphism. Let $\mathbb{Z}_n = \langle a \rangle$, so that $a$ is a generator of $\mathbb{Z}_n$. Define a map on generators
$
\:\:f_0 \colon Y \longrightarrow \mathbb Z_n,
\: f_0(y_j)=a \ \text{for all } 1\le j\le k.
$
By the universal mapping property of the free group, the map $f_0$ extends uniquely to a group homomorphism
$
\widetilde f \colon F(Y) \longrightarrow \mathbb Z_n
$
such that $\widetilde f(y_j)=a$ for all $j$. Assume that every relation $r\in R$ satisfies $\widetilde f(r)=1$, that is,
$R \subseteq \ker(\widetilde f)$. Then, by the universal mapping property of the quotient group
$G=\langle Y\mid R\rangle$, there exists a unique group homomorphism
$
\varphi \colon G \longrightarrow \mathbb Z_n
$
such that $\varphi \circ \pi = \widetilde f$.
In particular, we have $\varphi(y_j)=a$ for all $j$, and since $a$ generates
$\mathbb Z_n$, the homomorphism $\varphi$ is surjective. Set $H=\ker\varphi$.
Then $[G:H]=n$, so $H$ has exactly $n$ right cosets in $G$. For $a^i\in\mathbb Z_n$, we write $Ha^i$ to denote the right coset $Hg$,
where $g\in G$ is any element satisfying $\varphi(g)=a^i$.
This notation is well-defined since $\ker\varphi=H$. For the corresponding states we write
\[
x_i:=x_{Ha^i}, \qquad (0\le i\le n-1)
\]
with indices taken modulo $n$.

Let us consider the presentation $\mathcal P$ given in (\ref{pre1}). We have the coset decomposition
\begin{equation}\label{eq:general-coset}
x_{Hb}\, g
= \theta_{x_{Hb}}(g)\, x_{Hbg},
\end{equation}
for each $b,g\in G$.

Now fix $i$ with $0\le i\le n-1$ and a generator $y_j\in Y$.
Write $Ha^iy_j$ for the right coset $Hgy_j$, where $g\in G$ is any element with $\varphi(g)=a^i$. Since $\varphi(y_j)=a$, we have $Ha^i y_j = Ha^{i+1}$.
Therefore,
$
x_{H a^i y_j}=x_{H a^{i+1}}=x_{i+1}.
$

By
\eqref{eq:general-coset}, we obtain
\[
x_i y_j
= x_{Ha^i} y_j
= \theta_{x_{Ha^i}}(y_j)\, x_{Ha^i y_j}
= \theta_{x_i}(y_j)\, x_{i+1}.
\]

For each $i$ with $0\le i\le n-1$, let $\alpha_i$ be a permutation of $Y$
defined by $\theta_{x_i}(y_j)=y_{\alpha_i(j)}.$
With this notation, the above identity can be written as the basic rewriting rule
\begin{equation}\label{eq:basic-rewrite}
x_i y_j = y_{\alpha_i(j)} x_{i+1}.
\end{equation}
Thus, the family of permutations $\alpha_i : Y \longrightarrow Y$ encodes the rewriting rules induced by the coset decomposition of $G$
with respect to $H$. Note that the mutual actions in $\mathcal P$ become
\begin{equation}\label{yeni1}
x_i\triangleleft y_j = x_{i+1}
\:\text{and}\:
x_i\triangleright y_j = y_{\alpha_i(j)}.
\end{equation}

\begin{remark} \label{in-pe}
Consider the relation  $x_i y_j = y_{\alpha_i(j)} x_{i+1}$ given in (\ref{eq:basic-rewrite}). From this relation, one can derive the corresponding relations involving inverses: 
\[ x_i^{-1} y_j = y_{\alpha^{-1}_{i}(j)} x_{i+1}^{-1}, \:\: x_i y_j^{-1} = y_{\alpha_{i-1}(j)}^{-1} x_{i-1}, \:\: x_i^{-1} y_j^{-1} = y_{\alpha^{-1}_{i-1}(j)}^{-1} x_{i-1}^{-1}. \] 
Also we get  
$x_i y_{\alpha^{-1}_{i}(j)}= y_{\alpha_i({\alpha^{-1}_{i}(j)})} x_{i+1}=y_jx_{i+1}$
by taking ${\alpha^{-1}_{i}(j)}$ instead of $j$ in (\ref{eq:basic-rewrite}). This gives us $x_i\triangleleft y_{\alpha^{-1}_{i}(j)}=x_{i+1}$.
By considering $ x_i^{-1} y_j = y_{\alpha^{-1}_{i}(j)} x_{i+1}^{-1}$, we have 
\begin{equation}\label{main1}
x_i^{-1}\triangleleft y_j=x_{i+1}^{-1}=(x_i\triangleleft y_{\alpha^{-1}_{i}(j)})^{-1} \:\:
\text{and}\:\:\:
x^{-1}_i\triangleright y_j=y_{\alpha^{-1}_{i}(j)}
\end{equation}
Applying the rewriting rule (\ref{eq:basic-rewrite}) successively, we obtain
$$
x_iy_{j_1}y_{j_2}=y_{\alpha_i(j_1)} x_{i+1}y_{j_2}=y_{\alpha_i(j_1)}y_{\alpha_{i+1}(j_2)}x_{i+2}
$$
for $y_{j_1},y_{j_2} \in Y$. Hence, we obtain
\[
x_i \triangleright (y_{j_1} y_{j_2})
= y_{\alpha_i(j_1)} y_{\alpha_{i+1}(j_2)}
= (x_i \triangleright y_{j_1})
\bigl((x_i \triangleleft y_{j_1}) \triangleright y_{j_2}\bigr).
\]
Note that since the action is given by permutations, the map
$
x_i \triangleright y_j=y_{\alpha_i(j)}
$
is bijective on the generating set $Y$. Bijectivity of $\theta_{x_i}$ on the whole group $G$, which is required in Theorem~\ref{main-theorem}, does not follow from this alone and has to be checked for the given relators; see Example~\ref{ex:cor-variable-alpha-k}.
\end{remark}

If we consider the relations given Remark \ref{in-pe}, then more generally
they can be written in a uniform form as
\begin{equation}\label{main2}
x_iy_j^{\varepsilon_j}
=
y^{\varepsilon_j}_{{\alpha_{\,i+f_j(\varepsilon_j)}}(j)}
\, x_{\,i+\varepsilon_j} \:\:
\text{and} \:\:
x^{-1}_iy_j^{\varepsilon_j}
=
y^{\varepsilon_j}_{{\alpha^{-1}_{\,i+f_j(\varepsilon_j)}}(j)}
\, x^{-1}_{\,i+\varepsilon_j}
\end{equation}
where $\varepsilon_j = \pm1$ and
\[
f_j(\varepsilon_j)=
\begin{cases}
0, & \text{if } \varepsilon_j = 1,\\
-1, & \text{if } \varepsilon_j = -1
\end{cases}
\]
for $0\leq i \leq n-1 $ and $1\leq j \leq k $. 

Let $G$ be the group with presentation $\langle Y \mid R\rangle$, where $Y=\{y_1,y_2,\dots,y_k\}$ and let $X=\{x_0,x_1,\cdots,x_{n-1}\}$. Consider the relative group presentation
\begin{equation}\label{pre12}
\mathcal P_1
=
\langle X,\, Y
\mid
R, x_{i} y_j = (x_{i}\triangleright y_j)\,(x_{i}\triangleleft y_j)
\; (y_j \in Y,\; x_{i}\in X , 1 \leq j \leq k, 0 \leq i \leq n-1)
\rangle,
\end{equation}
where the operations $\triangleright$ and $\triangleleft$ are defined
in (\ref{yeni1}). The group defined by\/ $\mathcal P_1$ is the quotient
\begin{equation*}
M_1
=
F(X) * F(Y)
\big/
\big\langle\!\big\langle
R,x_i y_jx^{-1}_{i+1}y^{-1}_{\alpha_i(j)}  
\; (y_j \in Y,\; x_{i}\in X , 1 \leq j \leq k, 0 \leq i \leq n-1)
\big\rangle\!\big\rangle ,
\end{equation*}
where $\langle\!\langle \cdot \rangle\!\rangle$ denotes the normal closure in
the free product $F(X) * F(Y)$. Therefore, we obtain the following corollary for the group $M_1$.
\begin{corollary}\label{cor:coset-rewrite}
Let $M_1$ be the group defined by the relative presentation~\eqref{pre12} and
assume that
$
M_1 \cong G \bowtie F(X)
$
as in Theorem~\ref{main-theorem}.
Fix $x_i\in X$ $(0\le i\le n-1)$ and let
$
r
=
y_{j_1}^{\varepsilon_{j_1}}
y_{j_2}^{\varepsilon_{j_2}}
\cdots
y_{j_s}^{\varepsilon_{j_s}}
=1
$
be a defining relator of $G$, where
$y_{j_\ell}\in Y$ and $\varepsilon_{j_\ell}\in\{1,-1\}\:\: (1\leq l \leq s)$. Define integers
\[
\begin{aligned}
t_1 &= i + f_{j_1}(\varepsilon_{j_1}),\\
t_2 &= i + \varepsilon_{j_1} + f_{j_2}(\varepsilon_{j_2}),\\
&\ \vdots\\
t_s &= i + \varepsilon_{j_1} + \varepsilon_{j_2}
      + \cdots + \varepsilon_{j_{s-1}}
      + f_{j_s}(\varepsilon_{j_s}),
\end{aligned}
\]
with indices taken modulo $n$.
Then the following conditions 
\[ \begin{array}{c} \textnormal{(i)}\quad \varepsilon_{j_1}+\varepsilon_{j_2}+\cdots+\varepsilon_{j_s} \equiv 0 \pmod n, \\[10pt] \textnormal{(ii)}\quad y^{\varepsilon_{j_1}}_{\alpha_{t_1}(j_1)} y^{\varepsilon_{j_2}}_{\alpha_{t_2}(j_2)} \cdots y^{\varepsilon_{j_s}}_{\alpha_{t_s}(j_s)} = 1 \quad \text{in } G, \\[10pt] \textnormal{(iii)}\quad y^{\varepsilon_{j_1}}_{\alpha^{-1}_{t_1}(j_1)} y^{\varepsilon_{j_2}}_{\alpha^{-1}_{t_2}(j_2)} \cdots y^{\varepsilon_{j_s}}_{\alpha^{-1}_{t_s}(j_s)} = 1 \quad \text{in } G \end{array} \]
necessarily hold.
\end{corollary}
\begin{proof}
Fix $x_i\in X$ and let
$
r
=
y_{j_1}^{\varepsilon_{j_1}}
y_{j_2}^{\varepsilon_{j_2}}
\cdots
y_{j_s}^{\varepsilon_{j_s}}
=1
\:\:
(y_{j_\ell}\in Y,\ \varepsilon_{j_\ell}\in\{\ 1,-1\} \:(1\leq l \leq s))
$
be a defining relator of $G$. By construction, the epimorphism $\varphi\colon G\to \mathbb Z_n=\langle a\rangle$
satisfies $\varphi(y_j)=a$ for all $j$.
Hence
\[
1=\varphi(r)
=\varphi(y_{j_1})^{\varepsilon_{j_1}}\cdots \varphi(y_{j_s})^{\varepsilon_{j_s}}
=a^{\varepsilon_{j_1}+\cdots+\varepsilon_{j_s}}.
\]
Since $a$ has order $n$, this implies
$
\varepsilon_{j_1}+\varepsilon_{j_2}+\cdots+\varepsilon_{j_s}\equiv 0 \pmod n.
$
Since $M_1\cong G\bowtie F(X)$, the mutual actions
extend to all of $F(X)$ and satisfy the matched-pair identities in Theorem~\ref{main-theorem}. In particular,
Lemma~\ref{cv1} applied to the relator $r$ yields, for each $i$,
\begin{equation}\label{eq:theta-forward}
\theta_{x_i}(y_{j_1}^{\varepsilon_{j_1}})\,
\theta_{x_i\triangleleft y_{j_1}^{\varepsilon_{j_1}}}(y_{j_2}^{\varepsilon_{j_2}})
\cdots
\theta_{x_i\triangleleft (y_{j_1}^{\varepsilon_{j_1}}\cdots y_{j_{s-1}}^{\varepsilon_{j_{s-1}}})}
(y_{j_s}^{\varepsilon_{j_s}})
=1
\quad\text{in }G.
\end{equation}
We have 
$\:\:
\theta_{x_i}(y_{j_\ell}^{\varepsilon_{j_\ell}})
=
y^{\varepsilon_{j_\ell}}_{\alpha_{\,i+f_{j_\ell}(\varepsilon_{j_\ell})}(j_\ell)}
$
by (\ref{main2}).
Substituting these into~\eqref{eq:theta-forward} gives
\[
y^{\varepsilon_{j_1}}_{\alpha_{t_1}(j_1)}
y^{\varepsilon_{j_2}}_{\alpha_{t_2}(j_2)}\cdots
y^{\varepsilon_{j_s}}_{\alpha_{t_s}(j_s)}
=1
\quad\text{in }G,
\]
where
\[
t_\ell
=
i+\varepsilon_{j_1}+\cdots+\varepsilon_{j_{\ell-1}}+f_{j_\ell}(\varepsilon_{j_\ell})
\qquad(\ell=1,\dots,s).
\]
Similarly, applying Lemma~\ref{cvv1} to the relator $r$ yields
\begin{equation}\label{eq:theta-backward}
\theta_{x_i^{-1}}(y_{j_1}^{\varepsilon_{j_1}})\,
\theta_{x_i^{-1}\triangleleft y_{j_1}^{\varepsilon_{j_1}}}(y_{j_2}^{\varepsilon_{j_2}})
\cdots
\theta_{x_i^{-1}\triangleleft (y_{j_1}^{\varepsilon_{j_1}}\cdots y_{j_{s-1}}^{\varepsilon_{j_{s-1}}})}
(y_{j_s}^{\varepsilon_{j_s}})
=1
\quad\text{in }G.
\end{equation}
By (\ref{main2}), we have
$
\theta_{x_i^{-1}}(y_{j_\ell}^{\varepsilon_{j_\ell}})
=
y^{\varepsilon_{j_\ell}}_{\alpha^{-1}_{\,i+f_{j_\ell}(\varepsilon_{j_\ell})}(j_\ell)}
$
for each $\ell$. Substituting these into~\eqref{eq:theta-backward} yields
\[
y^{\varepsilon_{j_1}}_{\alpha^{-1}_{t_1}(j_1)}
y^{\varepsilon_{j_2}}_{\alpha^{-1}_{t_2}(j_2)}\cdots
y^{\varepsilon_{j_s}}_{\alpha^{-1}_{t_s}(j_s)}
=1
\quad\text{in }G,
\]
with the same integers $t_1,\dots,t_s$ as above.
We recall that we have also
\[
x_i\triangleleft y_{j_1}^{\varepsilon_{j_1}}\cdots y_{j_{s}}^{\varepsilon_{j_{s}}}
=
x_{\,i+\varepsilon_{j_1}+\cdots+\varepsilon_{j_{s}}}=x_i
\:\: \text{and}\:\:x_i^{-1}\triangleleft (y_{j_1}^{\varepsilon_{j_1}}\cdots y_{j_{s}}^{\varepsilon_{j_{s}}})
=
x_{\,i+\varepsilon_{j_1}+\cdots+\varepsilon_{j_{s}}}^{-1}=x^{-1}_i\:\:(\text{indices mod }n)
\]
by (\ref{main2}).
Consequently, it follows that conditions (i), (ii), and (iii) hold.
\end{proof}

Condition (i) is automatic in the present setting, since we assumed $R\subseteq\ker\widetilde f$. Conversely, conditions (ii) and (iii) are also sufficient.

\begin{proposition}\label{prop:cyclic-converse}
In the cyclic setting above, let $\alpha_0,\dots,\alpha_{n-1}$ be permutations of $\{1,\dots,k\}$, and suppose that conditions \textnormal{(ii)} and \textnormal{(iii)} of Corollary~\ref{cor:coset-rewrite} hold for every $i$ and every defining relator $r\in R$. Then the rules $x_iy_j=y_{\alpha_i(j)}\,x_{i+1}$ define bijective output maps $\theta_{x_i}\colon G\to G$ satisfying the cocycle rule \eqref{coset4}, and $M_1\cong G\bowtie F(X)$. Thus conditions \textnormal{(ii)} and \textnormal{(iii)}, for all $i$ and all $r\in R$, are necessary and sufficient for the rewriting rules \eqref{eq:basic-rewrite} to define a coset-based Zappa--Sz\'ep product.
\end{proposition}
\begin{proof}
The present setting is the special case $\Omega=\mathbb Z_n$, $\omega\cdot y_j=\omega+1$ and $\sigma_\omega=\alpha_\omega$ of the general case treated above, and $\mathcal P_1$ is the presentation \eqref{preper} for these data. By \eqref{main2}, the extension of $\theta_{x_i}$ to $F(Y)$ by the cocycle rule sends a letter $y_j$ read in state $x_l$ to $y_{\alpha_l(j)}$ and moves to $x_{l+1}$, and it sends a letter $y_j^{-1}$ read in state $x_l$ to $y_{\alpha_{l-1}(j)}^{-1}$ and moves to $x_{l-1}$. Hence condition (ii), for all $i$ and $r$, is exactly condition \eqref{condC} of Remark~\ref{compcoh}, and $\theta_{x_i}$ descends to a map $G\to G$ satisfying the cocycle rule.

It remains to prove \eqref{condB}. On $F(Y)$, two consecutive letters $z,z'$ with $z'\neq z^{-1}$ have images that do not cancel: for $z=y_j$, $z'=y_{j'}^{-1}$ ($j'\ne j$) the images are $y_{\alpha_l(j)}$ and $y_{\alpha_l(j')}^{-1}$, and for $z=y_j^{-1}$, $z'=y_{j'}$ ($j'\neq j$) they are $y_{\alpha_{l-1}(j)}^{-1}$ and $y_{\alpha_{l-1}(j')}$; letters of the same sign never cancel. So $\theta_{x_i}$ maps reduced words to reduced words of the same length. Let $\theta'_{x_i}$ be the map defined in the same way by the permutations $\alpha_l^{-1}$. It passes through the same states as $\theta_{x_i}$, so $\theta'_{x_i}$ and $\theta_{x_i}$ are mutually inverse bijections of $F(Y)$. Condition (iii) is condition \eqref{condC} for the permutations $\alpha_l^{-1}$, so $\theta'_{x_i}$ also descends to $G$, and the two induced maps are mutually inverse bijections of $G$. Now Proposition~\ref{thm:coset-permutation-ZS} gives $M_1\cong G\bowtie F(X)$.
\end{proof}

\begin{example}\label{ex:cor-variable-alpha-k}
Let $k\ge 3$ and $n\ge 2$. Consider the group
\[
G=\langle y_1,\dots,y_k \mid y_k^n=1\rangle
\ \cong\ 
F(y_1,\dots,y_{k-1}) * C_n,
\]
so that $y_1,\dots,y_k$ are distinct generators in $G$, and only $y_k$ has order $n$. Define an epimorphism $\varphi:G\twoheadrightarrow \mathbb{Z}_n=\langle a\rangle$ by
$
\varphi(y_j)=a \:\:(1\le j\le k).
$
This is well-defined since $\varphi(y_k^n)=a^n=1$, hence $\varphi$ is surjective.
Let $H=\ker\varphi$. Then $[G:H]=n$ and we choose coset representatives
$
X=\{x_0,x_1,\dots,x_{n-1}\},\:\:\text{where} \:\:
x_i:=x_{Ha^i}$ $ (0\le i\le n-1).
$
Since $\varphi(y_j)=a$, the induced right coset action satisfies
$
x_i\triangleleft y_j=x_{i+1}
\:\: (1\le j\le k),
$
with indices taken modulo $n$.

Now choose a \emph{non-constant} family of permutations
$
\alpha_i\in S_k \:\: (0\le i\le n-1),
$
such that each $\alpha_i$ fixes $k$, i.e.\ $\alpha_i(k)=k$ for all $i$.
Define the output action by
$
x_i\triangleright y_j:=y_{\alpha_i(j)}.
$
Then we get
$
x_i y_j = y_{\alpha_i(j)}\,x_{i+1}
\qquad (0\le i\le n-1,\ 1\le j\le k).
$
The presentation of $G$ has the defining relator $r=y_k^n=1$.
Condition \textnormal{(i)} holds since the exponent sum is $n\equiv 0\pmod n$.

For any fixed $i$, in Corollary~\ref{cor:coset-rewrite} we have $t_\ell=i+(\ell-1)$ (mod $n$),
and since $\alpha_{t_\ell}(k)=k$ for all $\ell \in \{ 1,2,\cdots,n\}$, condition \textnormal{(ii)} becomes
\[
y_{\alpha_{t_1}(k)}\,y_{\alpha_{t_2}(k)}\cdots y_{\alpha_{t_n}(k)}
=
y_k^n
=1
\quad\text{in }G.
\]
Similarly, \textnormal{(iii)} holds because $\alpha_{t_\ell}^{-1}(k)=k$:
\[
y_{\alpha_{t_1}^{-1}(k)}\,y_{\alpha_{t_2}^{-1}(k)}\cdots y_{\alpha_{t_n}^{-1}(k)}
=
y_k^n
=1
\quad\text{in }G.
\]

Since (ii) and (iii) hold for every $i$, Proposition~\ref{prop:cyclic-converse} shows that the maps $\theta_{x_i}$ are bijections of $G$ satisfying the cocycle rule.

We see that the associated coset-based Zappa--Sz\'ep presentation is
$$
\Big\langle
y_1,\dots,y_k,\ x_0,\dots,x_{n-1}
\ \Big|\
y_k^n=1,\
x_i y_j = y_{\alpha_i(j)} x_{i+1}\ (0\le i\le n-1,1\le j\le k)
\Big\rangle,
$$
with indices taken modulo $n$.
\end{example}

\section{Mealy Automata}

We recall that a \emph{Mealy automaton} is a tuple
$\mathcal A=(Q,\Sigma,\delta,\lambda)$, where $Q$ is a finite or countable set
of states, $\Sigma$ is an input alphabet,
and
\[
\delta \colon Q\times \Sigma \to Q,
\qquad
\lambda \colon Q\times \Sigma \to \Sigma
\]
are respectively the transition and output functions. For a state $q\in Q$ and an input letter $s\in\Sigma$, the automaton performs a transition
\[
q \xrightarrow{\; s \mid \lambda(q,s)\;} \delta(q,s),
\]
that is, it moves from the state $q$ to the state $\delta(q,s)$ while producing the
output letter $\lambda(q,s)$.
The functions $\delta$ and $\lambda$ extend naturally to words in $\Sigma^*$ by
iteration. A Mealy automaton $\mathcal A=(Q,\Sigma,\delta,\lambda)$ is said to be
\emph{invertible} if, for every state $q\in Q$, the output map
\[
\lambda_q \colon \Sigma \to \Sigma,\qquad \lambda_q(s)=\lambda(q,s),
\]
is a bijection.
\par
We now introduce the notion of a covering group, which will be used in Subsection~\ref{sec:covering-group}. Let $\mathcal A=(Q,\Sigma,\delta,\lambda)$ be a Mealy automaton.
A permutation $\phi\in \mathrm{Sym}(Q)$ is called a \emph{covering automorphism}
of $\mathcal A$ if for every $q\in Q$ and $s\in\Sigma$ we have
\[
\phi\bigl(\delta(q,s)\bigr)
   =\delta\bigl(\phi(q),s\bigr),
\qquad
\lambda\bigl(\phi(q),s\bigr)
    =\lambda(q,s).
\]
Equivalently, $\phi$ preserves every labelled transition:
\[
q \xrightarrow{\; s \mid \lambda(q,s)\;} \delta(q,s)
\quad\Longrightarrow\quad
\phi(q)\xrightarrow{\; s \mid \lambda(\phi(q),s)\;} \phi\bigl(\delta(q,s)\bigr).
\]
The set of all covering automorphisms forms a group under composition, called the
\emph{covering group} of $\mathcal A$ and denoted by
\[
\mathrm{Cov}(\mathcal A)
   \;=\;
\{\phi\in\mathrm{Sym}(Q)\mid \phi\text{ preserves all labelled transitions of }\mathcal A\}.
\]
\par
Detailed background on Mealy automata and the groups they generate can be found in \cite{BartholdiSilva2021} and \cite{Nekrashevych}.

\subsection{The automaton and the group it generates}
Now consider Theorem~\ref{main-theorem} and the group $M$ of \eqref{ters56}. Each defining relation $x_{Ha}\,g=(x_{Ha}\triangleright g)(x_{Ha}\triangleleft g)$ of \eqref{pre1} encodes simultaneously a state transition and an output, and this leads to the following automaton.

\begin{proposition}\label{mealy-monte}
Assume the hypotheses of Theorem~\ref{main-theorem}, and let $\Sigma\subseteq G$ be invariant under all output maps, that is, $\theta_{x_{Ha}}(\Sigma)=\Sigma$ for every state (for instance $\Sigma=G$). Let $\mathcal A_G=(X,\Sigma,\delta,\lambda)$ be the Mealy automaton with
\begin{equation}\label{eq:mealy-delta-basic}
\delta(x_{Ha},g)=x_{Ha}\triangleleft g=x_{Hag},
\end{equation}
\begin{equation}\label{eq:mealy-lambda-basic}
\lambda(x_{Ha},g)=x_{Ha}\triangleright g=\theta_{x_{Ha}}(g).
\end{equation}
Then $\mathcal A_G$ is invertible. Moreover, let $x\in X$ and $g_1\cdots g_n\in\Sigma^*$, and let $q_0=x$, $q_i=\delta(q_{i-1},g_i)$ and $u_i=\lambda(q_{i-1},g_i)$ $(1\le i\le n)$ be the states and the output letters of the run of $\mathcal A_G$ on $g_1\cdots g_n$ starting at $x$. Then:
\begin{enumerate}[label=\textnormal{(\alph*)}]
\item $q_i=x\triangleleft(g_1\cdots g_i)$ and $u_1u_2\cdots u_i=\theta_x(g_1\cdots g_i)$ for $1\le i\le n$;
\item $x\,g_1\cdots g_n=u_1u_2\cdots u_n\,q_n$ in $M$.
\end{enumerate}
\end{proposition}
\begin{proof}
Each $\theta_{x_{Ha}}$ is a bijection of $G$ with $\theta_{x_{Ha}}(\Sigma)=\Sigma$, so its restriction $\lambda_{x_{Ha}}$ is a permutation of $\Sigma$, and $\mathcal A_G$ is invertible. Part (a) follows by induction on $i$: we have $q_i=\bigl(x\triangleleft(g_1\cdots g_{i-1})\bigr)\triangleleft g_i=x\triangleleft(g_1\cdots g_i)$ by \eqref{coset2}, and
\[
u_1\cdots u_{i-1}u_i=\theta_x(g_1\cdots g_{i-1})\,\theta_{x\triangleleft(g_1\cdots g_{i-1})}(g_i)=\theta_x(g_1\cdots g_i)
\]
by \eqref{coset4}. For (b), Lemma~\ref{lemma-inverse-rewrite-2} with $w=x$ and $g=g_1\cdots g_n$ gives $x\,g=\theta_x(g)\,(x\triangleleft g)=u_1\cdots u_n\,q_n$ by (a).
\end{proof}

Thus the run of $\mathcal A_G$ on a word $g_1\cdots g_n$ computes the normal form of $x\,g_1\cdots g_n$ in $M\cong G\bowtie F(X)$ letter by letter, and the products of the output letters are the values of $\theta_x$ on the prefixes of the input.

\begin{remark}[Finite automata]\label{rem:finite}
The states of $\mathcal A_G$ are the letters $x_{Ha}$, one for each right coset, and not the elements of $F(X)$; although each $x_{Ha}$ has infinite order in $F(X)$ and in $M$, this plays no role for the automaton. Thus $\mathcal A_G$ is a finite automaton if and only if $[G:H]<\infty$ and the alphabet $\Sigma$ is finite. If $G$ is finite, one may take $\Sigma=G$; then the automaton is finite and, by Proposition~\ref{thm:autgroup} below, the group it generates is finite as well (see Example~\ref{ex:Z6-automaton}). If $G$ is infinite, one may take for $\Sigma$ a finite generating set of $G$ that is invariant under all output maps, when such a set exists. In Example~\ref{ex:non-automorphic} the set $\Sigma=\{s^{\pm1},t^{\pm1}\}$ is invariant, since $\theta_x(s^{\pm1})=s^{\pm1}$ for both states, $\theta_{x_0}(t^{\pm1})=t^{\pm1}$ and $\theta_{x_1}(t^{\pm1})=t^{\mp1}$; this gives a finite automaton with $2$ states and $4$ letters. In Example~\ref{ex:UTn} below no such set exists: the orbit of $t_{12}$ under the output maps is infinite, and every generating set contains an element outside $H$. In that example $\mathcal A$ has infinitely many states and an infinite alphabet. Examples~\ref{ex:cor-variable-alpha-k} and~\ref{ex:coxeter-coset-perm-unified}, read with the generating set $Y$ as alphabet, also give finite automata.
\end{remark}

We recall the terminology of \cite{Francoeur} (see also \cite[Section~1.10]{Nekrashevych}): a Mealy automaton with state set $Q$ and alphabet $A$ is \emph{reversible} if every transition map $\delta_a\colon Q\to Q$ is a bijection, and \emph{bireversible} if it is invertible and reversible and the map $(q,a)\mapsto(\lambda(q,a),\delta(q,a))$ is a bijection of $Q\times A$ onto $A\times Q$. The last condition says that the dual of the inverse automaton is invertible, which is the form of the definition used in \cite[Section~1.10]{Nekrashevych}, where it is attributed to \cite{MNS}.

\begin{proposition}[Bireversibility]\label{prop:bireversible}
Let $\theta$ be a family satisfying the cocycle rule \eqref{coset4} with all $\theta_{x_{Ha}}$ bijective, and consider the Mealy automaton with state set $X=\{x_{Ha}\}$, alphabet $G$, transition $\delta(x_{Ha},g)=x_{Hag}$ and output $\lambda(x_{Ha},g)=\theta_{x_{Ha}}(g)$. Then, besides the maps $\lambda_x=\theta_x$ being bijective (invertibility), each map $\delta_g\colon x\mapsto\delta(x,g)$ is a permutation of $X$ (reversibility), and the map
\[
\Phi\colon X\times G\longrightarrow G\times X,\qquad (x,g)\longmapsto\bigl(\lambda(x,g),\,\delta(x,g)\bigr)
\]
is a bijection. That is, the automaton is \emph{bireversible}.
\end{proposition}
\begin{proof}
Each $\delta_g$ is a permutation of the right cosets, with inverse $\delta_{g^{-1}}$, and each $\lambda_x$ is bijective by hypothesis. It remains to show that $\Phi$ is bijective. Let $T$ be a right transversal of $H$ in $G$. For a pair $(x_{Ht},g)$ with $t\in T$ put $c=tg$. Then $(t,g)\mapsto(t,c)$ is a bijection of $T\times G$, and by \eqref{class2} we have
\[
\Phi(x_{Ht},g)=\bigl(\kappa(t)^{-1}\kappa(c),\,x_{Hc}\bigr).
\]
Let $(u,x_{Hb})\in G\times X$ be given. We have to find exactly one pair $(t,c)\in T\times G$ with $\kappa(c)=\kappa(t)u$ and $Hc=Hb$. For each $t\in T$ there is exactly one $c_t$ with $\kappa(c_t)=\kappa(t)u$, because $\kappa$ is bijective. By \eqref{class1} we have $\kappa(Hc)=\rho(H)\kappa(c)$, and $\kappa$ is bijective, so $Hc_t=Hb$ holds if and only if $\rho(H)\kappa(t)u=\rho(H)\kappa(b)$. Now right multiplication by $u$ permutes the right cosets of $\rho(H)$, and by Theorem~\ref{thm:classification}(c) the elements $\kappa(t)$, $t\in T$, lie in pairwise distinct right cosets of $\rho(H)$ and meet every right coset. Hence the cosets $\rho(H)\kappa(t)u$, $t\in T$, are pairwise distinct and cover all right cosets, so exactly one $t$ satisfies the condition.
\end{proof}

\begin{remark}
Let $G$ be finite. By Proposition~\ref{prop:bireversible}, each of the $|\mathrm{Inj}(H,G)|\,(m-1)!\,|H|^{m-1}$ bijective families of Theorem~\ref{thm:classification}(d) gives a finite bireversible Mealy automaton with $m$ states over an alphabet of $|G|$ letters. For instance, the pairs $(\mathbb Z_4,\mathbb Z_2)$, $(\mathbb Z_6,\mathbb Z_2)$, $(S_3,C_2)$ and $(D_4,C_2)$ give $2$, $8$, $24$ and $240$ bireversible automata, respectively. The groups generated by these automata are described in Proposition~\ref{thm:autgroup} below; for finite $G$ they are always finite. Hence this family of automata gives no information on the open question whether a group generated by a bireversible automaton can be just infinite \cite{Francoeur}.
\end{remark}

\begin{proposition}[The group generated by the automaton]\label{thm:autgroup}
Let $\theta$ be a family satisfying the cocycle rule \eqref{coset4} with all $\theta_{x_{Ha}}$ bijective, and let $\mathcal A=(X,G,\delta,\lambda)$ be the associated Mealy automaton. Let $\mathcal G(\mathcal A)$ be the group of automorphisms of the rooted tree $G^*$ generated by the states $x\in X$, and let $P=\langle\theta_x\mid x\in X\rangle\le\mathrm{Sym}(G)$. Then $x\mapsto\theta_x$ extends to an isomorphism
\[
\mathcal G(\mathcal A)\;\cong\;P .
\]
In particular:
\begin{enumerate}[label=\textnormal{(\alph*)}]
\item if $G$ is finite, then $\mathcal G(\mathcal A)$ is finite, indeed isomorphic to a subgroup of $\mathrm{Sym}(G\setminus\{1\})$;
\item if all output maps equal one automorphism $\psi$, then $\mathcal G(\mathcal A)$ is cyclic, generated by $\psi$.
\end{enumerate}
\end{proposition}
\begin{proof}
For $n\ge1$ consider the map $\Psi_n\colon G^n\to G^n$ defined by \[\Psi_n(g_1\cdots g_n)=(g_1,\,g_1g_2,\,\dots,\,g_1g_2\cdots g_n).\] It is a bijection, since its inverse is given by taking successive quotients. Let $x=x_{Ha}$ be a state and let $g_1\cdots g_n$ be a word. The automaton passes through the states $q_i=x\triangleleft(g_1\cdots g_i)$ and gives the output letters $u_i=\theta_{q_{i-1}}(g_i)$ for $i=1,\dots,n$. By Proposition~\ref{mealy-monte}(a),
\[
u_1u_2\cdots u_i=\theta_x(g_1\cdots g_i)\qquad(1\le i\le n).
\]
Hence, if $\Psi_n(g_1\cdots g_n)=(c_1,\dots,c_n)$, then
\[
\Psi_n\bigl(x(g_1\cdots g_n)\bigr)=\bigl(\theta_x(c_1),\dots,\theta_x(c_n)\bigr).
\]
This means that in the coordinates given by $\Psi_n$ every state acts by $\theta_x$ on each coordinate, and the same holds for inverses of states and for all their products. Therefore the action of $\mathcal G(\mathcal A)$ on $G^n$ is conjugate, through $\Psi_n$, to the diagonal action of $P$ on $G^n$. The diagonal action is faithful, because $P$ acts faithfully on $G$. The action on $G^n$ is the restriction of the action on $G^{n+1}$ to the first $n$ letters, so $\mathcal G(\mathcal A)$ acts faithfully on $G^*$, and it is isomorphic to $P$. Finally $\theta_x(1)=1$, so $P$ fixes $1\in G$, and this gives (a). Part (b) is clear.
\end{proof}

\begin{remark}\label{rem:autgroup-data}
By Proposition~\ref{thm:autgroup}, the group generated by the automaton is the permutation group of the alphabet generated by the output maps $\theta_{x_{Ha}}=L_{\kappa(a)^{-1}}\circ\kappa\circ L_a$ (see Theorem~\ref{thm:classification}). For the finite bijective families we computed these groups by computer. On $(S_3,C_2)$ the $24$ families give groups of orders $1$, $2$, $3$, $4$, $8$, $20$ and $120$. On $(D_4,C_2)$ the groups have orders $1$, $2$, $3$, $4$, $6$, $8$, $12$, $16$, $21$, $24$, $42$, $144$, $168$, $2520$ and $5040$, the last one being $|\mathrm{Sym}(7)|$. In Example~\ref{ex:UTn} the maps $\theta_{x_k}$ commute, since $\theta_{x_k}\theta_{x_l}(g)=g\,c^{2(k+l)\varphi(g)+2\varphi(g)^2}$, and $\theta_{x_1}$ has infinite order. So the group generated is infinite abelian.
\end{remark}

\begin{example}[An infinite non-automorphic automaton]\label{ex:UTn}
We now give an explicit infinite example over the group $G=UT_n(\mathbb Z)$ of upper unitriangular $n\times n$ integer matrices ($n\ge 3$), in which the output maps are bijective, state--dependent and not homomorphisms. For $1\le i<j\le n$ let $t_{ij}=I_n+E_{ij}$ be the elementary transvections, and put
\[
c:=t_{1n},\qquad \varphi\colon G\twoheadrightarrow\mathbb Z,\quad \varphi(g)=g_{12}.
\]
Then $\varphi$ is a surjective homomorphism, $c$ is central in $G$, and $\varphi(c)=0$ because $n\ge3$. Let $H=\ker\varphi$; it is normal, and $Ha\mapsto\varphi(a)$ identifies $G/H$ with $\mathbb Z$. We therefore write $x_k$ for the state $x_{Ha}$ with $\varphi(a)=k$, so that $X=\{x_k\mid k\in\mathbb Z\}$ and $x_k\triangleleft g=x_{k+\varphi(g)}$.

Define $\kappa\colon G\to G$ by $\kappa(g)=g\,c^{\varphi(g)^2}$. For $h\in H$ we have $\kappa(hg)=hg\,c^{\varphi(g)^2}=\kappa(h)\kappa(g)$, so \eqref{class1} holds. Moreover $\varphi(\kappa(g))=\varphi(g)$, and $\kappa$ is bijective with inverse $y\mapsto y\,c^{-\varphi(y)^2}$. By Theorem~\ref{thm:classification}, formula \eqref{class2} defines admissible bijective output maps; since $c$ is central they are
\[
\theta_{x_k}(g)=\kappa(a)^{-1}\kappa(ag)=g\,c^{\,2k\varphi(g)+\varphi(g)^2}\qquad(\varphi(a)=k).
\]
The cocycle rule $\theta_{x_k}(g_1g_2)=\theta_{x_k}(g_1)\,\theta_{x_{k+\varphi(g_1)}}(g_2)$ holds by Theorem~\ref{thm:classification}(b); it can also be seen directly, since with $p=\varphi(g_1)$, $q=\varphi(g_2)$ one has $2k(p+q)+(p+q)^2=\bigl(2kp+p^2\bigr)+\bigl(2(k+p)q+q^2\bigr)$, and $c$ is central. None of the maps $\theta_{x_k}$ is a homomorphism: for $x=t_{12}$ we get $\theta_{x_0}(x^2)=x^2c^4\neq x^2c^2=\theta_{x_0}(x)^2$.

Let $\mathcal A=(X,G,\delta,\lambda)$ be the associated Mealy automaton, with
\[
\delta(x_k,g)=x_{k+\varphi(g)},\qquad \lambda(x_k,g)=g\,c^{\,2k\varphi(g)+\varphi(g)^2}.
\]
Its transitions are shown in Figure~\ref{fig:UTn}; since $\varphi$ and $c$ are explicit, the automaton can be implemented directly. Every $\lambda_{x_k}\colon G\to G$ is a bijection, so $\mathcal A$ is invertible (on the alphabet $G$, which is invariant under all $\theta_{x_k}$).

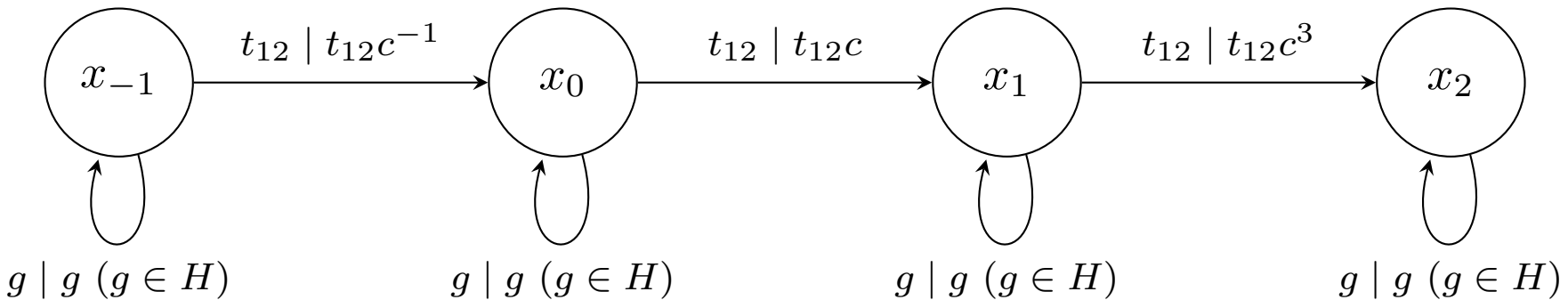
\begin{figure}[ht]
\centering
\begin{tikzpicture}[>=stealth,->,auto,
  state/.style={circle,draw,minimum size=11mm,font=\small},
  node distance=33mm]
\node[state] (m1) {$x_{-1}$};
\node[state,right of=m1] (x0) {$x_0$};
\node[state,right of=x0] (x1) {$x_1$};
\node[state,right of=x1] (x2) {$x_2$};
\path (m1) edge node[above,font=\scriptsize] {$t_{12}\mid t_{12}c^{-1}$} (x0);
\path (x0) edge node[above,font=\scriptsize] {$t_{12}\mid t_{12}c$} (x1);
\path (x1) edge node[above,font=\scriptsize] {$t_{12}\mid t_{12}c^{3}$} (x2);
\foreach \s in {m1,x0,x1,x2}
  \path (\s) edge[loop below] node[font=\scriptsize] {$g\mid g\ (g\in H)$} (\s);
\end{tikzpicture}
\caption{Part of the Mealy automaton of Example~\ref{ex:UTn}: the transitions on the letter $t_{12}$ and the loops on letters of $H=\ker\varphi$.}
\label{fig:UTn}
\end{figure}

The covering group of $\mathcal A$ is trivial (Example~\ref{ex:UTn-cov} below), although $H$ is normal and $N_G(H)/H\cong\mathbb Z$.
\end{example}

\begin{example}[A finite non-automorphic automaton]\label{ex:Z6-automaton}
Consider the family of Example~\ref{ex:Z6}: $G=\mathbb Z_6$, $H=\{0,3\}$, and the three states $x_0,x_1,x_2$, where $x_a$ corresponds to the coset $a+H$. The automaton $\mathcal A=(X,\mathbb Z_6,\delta,\lambda)$ has $\delta(x_a,g)=x_{a+g\ (\mathrm{mod}\ 3)}$ and $\lambda(x_a,g)=\theta_{x_a}(g)=\kappa(a+g)-\kappa(a)$. It is a finite automaton with $3$ states over an alphabet of $6$ letters. Its transitions are listed in Table~\ref{tab:Z6}; the entry in row $x_a$ and column $g$ is $\lambda(x_a,g)\mid\delta(x_a,g)$.
\begin{table}[ht]
\centering
\begin{tabular}{c|cccccc}
 & $0$ & $1$ & $2$ & $3$ & $4$ & $5$\\ \hline
$x_0$ & $0\mid x_0$ & $1\mid x_1$ & $5\mid x_2$ & $3\mid x_0$ & $4\mid x_1$ & $2\mid x_2$\\
$x_1$ & $0\mid x_1$ & $4\mid x_2$ & $2\mid x_0$ & $3\mid x_1$ & $1\mid x_2$ & $5\mid x_0$\\
$x_2$ & $0\mid x_2$ & $4\mid x_0$ & $5\mid x_1$ & $3\mid x_2$ & $1\mid x_0$ & $2\mid x_1$
\end{tabular}
\caption{The transitions of the automaton of Example~\ref{ex:Z6-automaton}.}
\label{tab:Z6}
\end{table}
The transitions on the letter $1$ and the loops on the letters of $H$ are shown in Figure~\ref{fig:Z6}. No output map is a homomorphism (Corollary~\ref{cor:dichotomy}), and the three output maps are pairwise distinct. The automaton is bireversible by Proposition~\ref{prop:bireversible}. As permutations of $\mathbb Z_6$ we have $\theta_{x_0}=(2\ 5)$, $\theta_{x_1}=(1\ 4)$ and $\theta_{x_2}=(1\ 4)(2\ 5)$, so by Proposition~\ref{thm:autgroup} the group generated by the automaton is isomorphic to $\langle(1\ 4),(2\ 5)\rangle\cong C_2\times C_2$. Its covering group is trivial, although $N_G(H)/H\cong\mathbb Z_3$ (Remark~\ref{rem:cov-strict}).

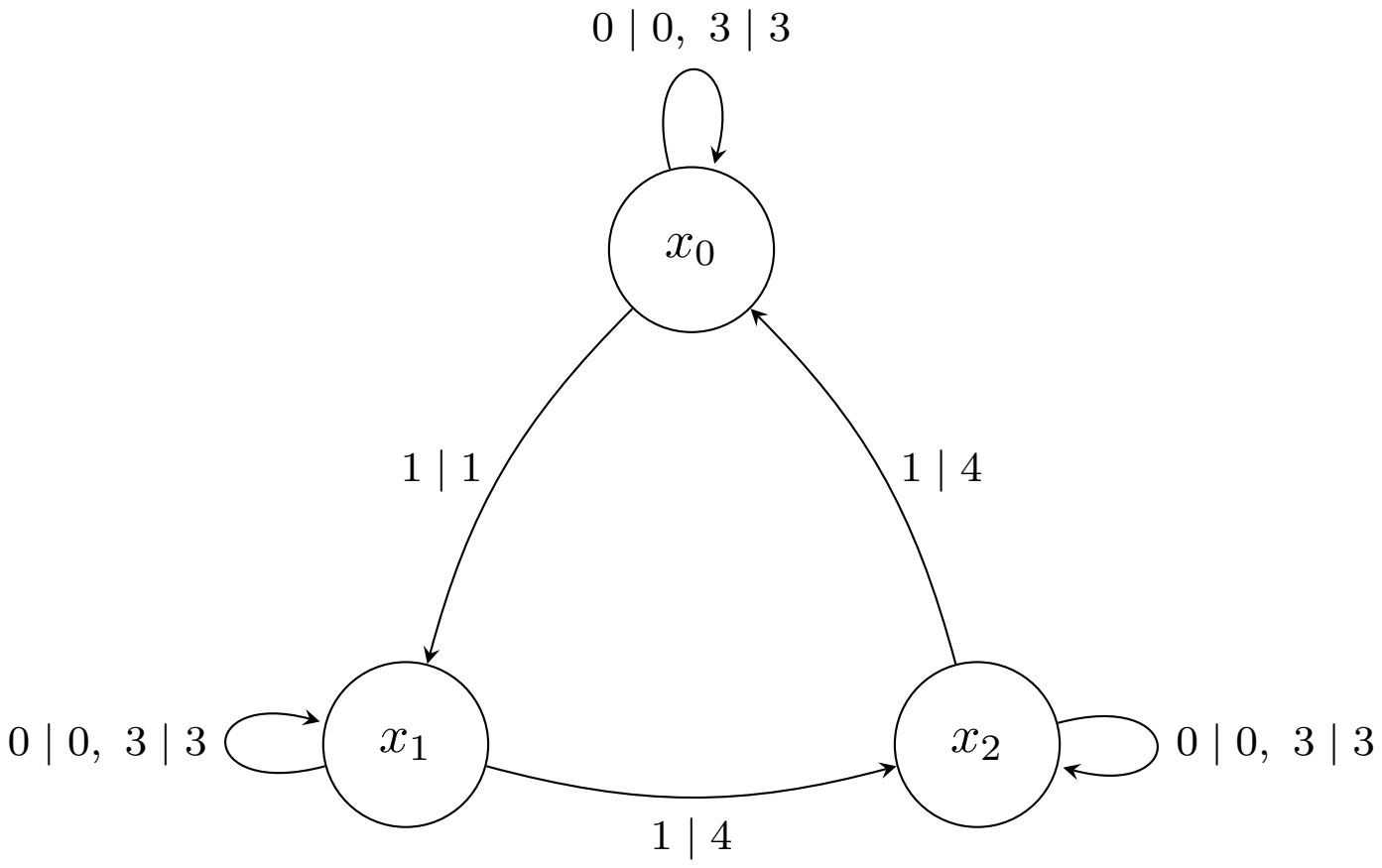
\begin{figure}[ht]
\centering
\begin{tikzpicture}[>=stealth,->,auto,
  state/.style={circle,draw,minimum size=11mm,font=\small}]
\node[state] (x0) at (90:2.2) {$x_0$};
\node[state] (x1) at (210:2.2) {$x_1$};
\node[state] (x2) at (330:2.2) {$x_2$};
\path (x0) edge[bend right=15] node[left,font=\scriptsize] {$1\mid 1$} (x1);
\path (x1) edge[bend right=15] node[below,font=\scriptsize] {$1\mid 4$} (x2);
\path (x2) edge[bend right=15] node[right,font=\scriptsize] {$1\mid 4$} (x0);
\path (x0) edge[loop above] node[font=\scriptsize] {$0\mid0,\ 3\mid3$} (x0);
\path (x1) edge[loop left] node[font=\scriptsize] {$0\mid0,\ 3\mid3$} (x1);
\path (x2) edge[loop right] node[font=\scriptsize] {$0\mid0,\ 3\mid3$} (x2);
\end{tikzpicture}
\caption{Part of the finite automaton of Example~\ref{ex:Z6-automaton}: the transitions on the letter $1$ and the loops on the letters of $H=\{0,3\}$.}
\label{fig:Z6}
\end{figure}
\end{example}

\subsection{The covering group}\label{sec:covering-group}
Let $N_G(H)=\{\nu\in G\mid \nu H\nu^{-1}=H\}$ be the normalizer of $H$ in $G$. It acts on the right cosets of $H$ from the left by $\nu\cdot Ha=H\nu a$, since $\nu Ha=\nu H\nu^{-1}\nu a=H\nu a$ for $\nu\in N_G(H)$.

\begin{remark}\label{rem:schreier}
If the outputs are ignored, the transitions $x_{Ha}\xrightarrow{\;g\;}x_{Hag}$ form the Schreier coset graph of $G$ with respect to $H$, with all elements of $G$ as labels. It is well known that the label-preserving automorphisms of this graph are exactly the maps $Ha\mapsto H\nu a$ with $\nu\in N_G(H)$, and that they form a group isomorphic to $N_G(H)/H$; this part is also contained in the proof below. Thus $N_G(H)/H$ is the natural upper bound for $\mathrm{Cov}(\mathcal A)$, and the content of Theorem~\ref{prop:cov-action} is the effect of the outputs: they cut $N_G(H)$ down to the subgroup $N_\kappa$ determined by $\kappa$.
\end{remark}

\begin{theorem}[Covering group]\label{prop:cov-action}
Let $G$ be a group, $H\le G$, let $\theta$ be a family of maps satisfying the cocycle rule \eqref{coset4} with all $\theta_{x_{Ha}}$ bijective, and put $\kappa=\theta_{x_H}$. Let $\mathcal A=(X,G,\delta,\lambda)$ be the associated invertible Mealy automaton, with $\delta(x_{Ha},g)=x_{Hag}$ and $\lambda(x_{Ha},g)=\theta_{x_{Ha}}(g)$. Put
\[
N_\kappa=\{\nu\in N_G(H)\mid \kappa(\nu a)=\kappa(\nu)\kappa(a)\ \text{for all }a\in G\}.
\]
Then $N_\kappa$ is a subgroup of $N_G(H)$ containing $H$, and
\[
\nu\longmapsto\varphi_\nu,\qquad \varphi_\nu(x_{Ha})=x_{H\nu a},
\]
induces an isomorphism $N_\kappa/H\cong\mathrm{Cov}(\mathcal A)$. In particular $\mathrm{Cov}(\mathcal A)$ is isomorphic to a subgroup of $N_G(H)/H$, and $\mathrm{Cov}(\mathcal A)\cong N_G(H)/H$ if and only if $N_\kappa=N_G(H)$.
\end{theorem}
\begin{proof}
First we show that $N_\kappa$ is a subgroup. We have $H\subseteq N_\kappa$ by \eqref{class1}. Let $\nu,\mu\in N_\kappa$. If we take $a=\mu$ in the condition for $\nu$, we get $\kappa(\nu\mu)=\kappa(\nu)\kappa(\mu)$. Then
\[
\kappa(\nu\mu a)=\kappa(\nu)\kappa(\mu a)=\kappa(\nu)\kappa(\mu)\kappa(a)=\kappa(\nu\mu)\kappa(a).
\]
Next, the condition for $\nu$ applied to $\nu^{-1}a$ gives $\kappa(a)=\kappa(\nu)\kappa(\nu^{-1}a)$, that is, $\kappa(\nu^{-1}a)=\kappa(\nu)^{-1}\kappa(a)$. For $a=1$ this reads $\kappa(\nu^{-1})=\kappa(\nu)^{-1}$, and so $\kappa(\nu^{-1}a)=\kappa(\nu^{-1})\kappa(a)$. Thus $\nu\mu,\nu^{-1}\in N_\kappa$.

Now let $\nu\in N_\kappa$. We show that $\varphi_\nu$ is a covering automorphism. Since $\nu\in N_G(H)$, for $h\in H$ we have $H\nu ha=H(\nu h\nu^{-1})\nu a=H\nu a$. So $\varphi_\nu$ is a well defined map of $X$, and it is a bijection with inverse $\varphi_{\nu^{-1}}$. Clearly $\varphi_\nu(x_{Ha}\triangleleft g)=x_{H\nu ag}=\varphi_\nu(x_{Ha})\triangleleft g$. Further, by \eqref{class2}, $\kappa(\nu a)=\kappa(\nu)\kappa(a)$ and $\kappa(\nu ag)=\kappa(\nu)\kappa(ag)$, we get
\[
\theta_{x_{H\nu a}}(g)=\kappa(\nu a)^{-1}\kappa(\nu ag)=\kappa(a)^{-1}\kappa(ag)=\theta_{x_{Ha}}(g),
\]
so the outputs are preserved.

Conversely, let $\varphi\in\mathrm{Cov}(\mathcal A)$ and $\varphi(x_H)=x_{H\nu}$. Since $\varphi$ commutes with $\delta$, we have $\varphi(x_{Hg})=x_{H\nu g}$ for all $g$. As $x_{Hhg}=x_{Hg}$ for $h\in H$, we get $H\nu hg=H\nu g$, that is, $\nu h\nu^{-1}\in H$, so $\nu H\nu^{-1}\subseteq H$. The inverse $\varphi^{-1}$ is also a covering automorphism, say $\varphi^{-1}(x_H)=x_{H\mu}$. Then $\mu H\mu^{-1}\subseteq H$, and $\varphi(x_{H\mu})=x_H$ gives $\nu\mu\in H$. Hence $\mu\in\nu^{-1}H$ and $\mu H\mu^{-1}=\nu^{-1}H\nu\subseteq H$, so $H\subseteq\nu H\nu^{-1}$, and therefore $\nu\in N_G(H)$. Now the preservation of outputs at the state $x_H$ reads $\theta_{x_{H\nu}}(g)=\theta_{x_H}(g)=\kappa(g)$ for all $g\in G$. By \eqref{class2} this is $\kappa(\nu)^{-1}\kappa(\nu g)=\kappa(g)$, that is, $\kappa(\nu g)=\kappa(\nu)\kappa(g)$ for all $g$. Hence $\nu\in N_\kappa$.

Finally, the map $\nu\mapsto\varphi_\nu$ is a homomorphism, because $\varphi_\nu\varphi_\mu(x_{Ha})=x_{H\nu\mu a}$. It is onto $\mathrm{Cov}(\mathcal A)$ by the previous step, and $\varphi_\nu=\mathrm{id}$ if and only if $H\nu=H$, that is, $\nu\in H$.
\end{proof}

\begin{corollary}\label{cor:cov-const}
If all output maps coincide with one automorphism $\psi\in\mathrm{Aut}(G)$, then $\kappa=\psi$, $N_\kappa=N_G(H)$, and $\mathrm{Cov}(\mathcal A)\cong N_G(H)/H$.
\end{corollary}
\begin{proof}
By Remark~\ref{rem:const-aut}, $\kappa=\psi$ is a homomorphism, so the condition defining $N_\kappa$ holds for every $\nu\in N_G(H)$.
\end{proof}

\begin{remark}\label{lem:Cov-Aut}
Each $\varphi\in\mathrm{Cov}(\mathcal A)$ induces an automorphism $\alpha_\varphi$ of the group $M$ of \eqref{ters56} that fixes $G$ pointwise and sends $x_{Ha}$ to $\varphi(x_{Ha})$: since $\varphi(x_{Ha}\triangleleft g)=\varphi(x_{Ha})\triangleleft g$ and $\varphi(x_{Ha})\triangleright g=x_{Ha}\triangleright g$, it maps defining relators of \eqref{ters56} to defining relators, and $\alpha_{\varphi^{-1}}$ is its inverse. Hence $\varphi\mapsto\alpha_\varphi$ is a homomorphism $\mathrm{Cov}(\mathcal A)\to\mathrm{Aut}(M)$, and the semidirect product $M\rtimes_\alpha\mathrm{Cov}(\mathcal A)$ is defined.
\end{remark}

\begin{example}\label{ex:dihedral-2n}
Let
$
D_{2n}
=\langle r,s \mid r^{2n}=1,\ s^2=1,\ srs=r^{-1}\rangle
$
be the dihedral group of order $4n$, and let
$
H=\langle r^{n}\rangle=\{1,r^{n}\}.
$
Then $H$ is central of order~$2$, hence normal in $D_{2n}$ and
\[
N_{D_{2n}}(H)=D_{2n},\qquad D_{2n}/H\cong D_n,
\]
where $D_n$ is the dihedral group of order $2n$.  
The right cosets of $H$ in $D_{2n}$ are
\[
D_{2n}/H=\{Hr^k,\ Hr^k s \mid 0\le k\le n-1\},
\]
and we take the state set
$
X=\{x_{Ha}\mid a\in D_{2n}\}.
$

Define the right action and left action by
\[
x_{Ha}\triangleleft g = x_{Hag},
\qquad
x_{Ha}\triangleright g = \theta(g),
\qquad (a,g\in D_{2n}),
\]
where $\theta\in\mathrm{Aut}(D_{2n})$ is the automorphism
$
\theta(r)=r^{-1},\:\: \theta(s)=s.
$
Then the matched--pair axioms hold, and the relative presentation
\[
\mathcal P'
=
\bigl\langle D_{2n}, X 
\mid
x_{Ha} g = (x_{Ha}\triangleright g)(x_{Ha}\triangleleft g)
\ (a,g\in D_{2n})
\bigr\rangle
\]
defines a Zappa--Sz\'ep product
$
M\cong D_{2n}\bowtie F(X)
$
by Theorem~\ref{main-theorem}.

The presentation $\mathcal P'$ also defines an (invertible) Mealy automaton
\[
\mathcal A=(X,D_{2n},\delta,\lambda),
\qquad
\delta(x_{Ha},g)=x_{Hag},
\quad
\lambda(x_{Ha},g)=\theta(g),
\]
and the normalizer action of $D_{2n}$ on $D_{2n}/H$ induces an action by
covering automorphisms on $\mathcal A$.  Since $H\trianglelefteq D_{2n}$ and all output maps equal the automorphism $\theta$, Corollary~\ref{cor:cov-const} yields
\[
\mathrm{Cov}(\mathcal A)\cong N_{D_{2n}}(H)/H
\cong D_{2n}/H\cong D_n.
\]
For $n=2$ this gives $D_4$ with $\mathrm{Cov}(\mathcal A)\cong V_4$. By Remark~\ref{lem:Cov-Aut}, the induced action of $\mathrm{Cov}(\mathcal A)$ on $M$ gives a non-trivial
semidirect product
\[
\mathcal M
\;=\;
\bigl(D_{2n}\bowtie F(X)\bigr)\rtimes \mathrm{Cov}(\mathcal A).
\]
\end{example}

\begin{remark}\label{rem:cov-strict}
Without the hypothesis of Corollary~\ref{cor:cov-const}, the group $N_G(H)/H$ can be strictly larger than $\mathrm{Cov}(\mathcal A)$. In Example~\ref{ex:Z6} we have $N_G(H)/H\cong\mathbb Z_3$, whereas $N_\kappa=H$, so $\mathrm{Cov}(\mathcal A)$ is trivial. Indeed, for $\nu\in\{1,2,4,5\}$ already $a=1$ or $a=2$ violates $\kappa(\nu+a)=\kappa(\nu)+\kappa(a)$. Computing $N_\kappa$ for all admissible bijective families on $(\mathbb Z_4,\mathbb Z_2)$, $(\mathbb Z_6,\mathbb Z_2)$, $(S_3,C_2)$ and $(D_4,C_2)$, we find that the covering group is strictly smaller than $N_G(H)/H$ for $6$ of the $8$ families on $(\mathbb Z_6,\mathbb Z_2)$ and for $192$ of the $240$ families on $(D_4,C_2)$.
\end{remark}

The bound of Theorem~\ref{prop:cov-action} is attained in a strong sense: for abelian $G$, every intermediate subgroup can occur as $N_\kappa$.

\begin{proposition}[Realizing intermediate subgroups]\label{prop:realize}
Let $G$ be an abelian group, written additively, let $H\le K\le G$ with $K\neq G$, and let $c\in K$. Assume that either $[G:K]\ge3$ and $c\neq0$, or $[G:K]=2$ and $2c\neq0$. Define $\kappa\colon G\to G$ by
\[
\kappa(g)=g\quad(g\in K),\qquad \kappa(g)=g+c\quad(g\notin K).
\]
Then $\kappa$ is bijective and satisfies \eqref{class1} with $\rho=\mathrm{id}_H$, so \eqref{class2} defines an admissible bijective family. For the associated automaton $\mathcal A$ we have $N_\kappa=K$ and $\mathrm{Cov}(\mathcal A)\cong K/H$, and no output map is a homomorphism.
\end{proposition}

\begin{proof}
Since $c\in K$, the map $\kappa$ sends every coset of $K$ into itself; it is the identity on $K$ and a translation by $c$ on every other coset, so it is bijective. Let $h\in H$ and $g\in G$. Since $H\le K$, we have $h+g\in K$ if and only if $g\in K$, and hence $\kappa(h+g)=h+\kappa(g)=\kappa(h)+\kappa(g)$; this is \eqref{class1} with $\rho=\mathrm{id}_H$. As $G$ is abelian, $N_G(H)=G$.

If $\nu\in K$, then $\nu+a\in K$ if and only if $a\in K$, so $\kappa(\nu+a)=\nu+\kappa(a)=\kappa(\nu)+\kappa(a)$ for all $a$, and $K\subseteq N_\kappa$. Let $\nu\notin K$. If $[G:K]\ge3$, choose $a$ outside the two cosets $K$ and $-\nu+K$. Then $a\notin K$ and $\nu+a\notin K$, so $\kappa(\nu+a)=\nu+a+c$, whereas $\kappa(\nu)+\kappa(a)=\nu+a+2c$; these differ because $c\neq0$. If $[G:K]=2$, take $a=\nu$. Then $2\nu\in K$, so $\kappa(2\nu)=2\nu$, whereas $\kappa(\nu)+\kappa(\nu)=2\nu+2c$; these differ because $2c\neq0$. In both cases $\nu\notin N_\kappa$. Hence $N_\kappa=K$, and Theorem~\ref{prop:cov-action} gives $\mathrm{Cov}(\mathcal A)\cong K/H$. Finally, $N_\kappa\neq G$, so $\kappa$ is not a homomorphism, and by Corollary~\ref{cor:dichotomy} no output map is a homomorphism.
\end{proof}

\begin{corollary}\label{cor:cyclic-spectrum}
Let $G=\mathbb Z_n$ with $n\ge5$, and let $H$ be a nontrivial subgroup of $G$. Then every subgroup of $G/H$ is isomorphic to the covering group of the automaton of some admissible bijective family on $(G,H)$.
\end{corollary}

\begin{proof}
The subgroups of $G/H$ are the groups $K/H$ with $H\le K\le G$. For $K=G$ take the constant family $\theta_{x_{Ha}}=\mathrm{id}$ (Corollary~\ref{cor:cov-const}). Let $K\neq G$; then $K\neq0$ since $H\neq0$. If $[G:K]\ge3$, take any $c\neq0$ in $K$. If $[G:K]=2$, then $|K|=n/2\ge3$, and a generator $c$ of the cyclic group $K$ satisfies $2c\neq0$. Proposition~\ref{prop:realize} gives $\mathrm{Cov}(\mathcal A)\cong K/H$.
\end{proof}

The hypotheses of Corollary~\ref{cor:cyclic-spectrum} cannot simply be dropped: a computer search over all bijective families shows, for instance, that for $G=\mathbb Z_4$ and $H=0$ no family has a covering group of order $2$.

\begin{example}[An intermediate covering group]\label{ex:Z8}
We illustrate Proposition~\ref{prop:realize} with $G=\mathbb Z_8$, $H=\{0,4\}$, $K=\{0,2,4,6\}$ and $c=2$; here $[G:K]=2$ and $2c=4\neq0$, and the map of the proposition is $\kappa(g)=g+2$ for odd $g$ and $\kappa(g)=g$ for even $g$. Then $m=4$, $N_G(H)=G$, and Proposition~\ref{prop:realize} gives
\[
\mathrm{Cov}(\mathcal A)\cong K/H\cong\mathbb Z_2,\qquad\text{whereas}\qquad N_G(H)/H\cong\mathbb Z_4,
\]
so both inclusions in $H\le N_\kappa\le N_G(H)$ are strict. Write $x_a$ for the state corresponding to the coset $a+H$ $(a=0,1,2,3)$, and let $\tau\colon G\to G$ be the permutation that fixes the even elements and sends $g\mapsto g+2$ for odd $g$, that is, $\tau=(1\ 3\ 5\ 7)$. By \eqref{class2},
\[
\theta_{x_a}=\tau\quad(a\text{ even}),\qquad \theta_{x_a}=\tau^{-1}\quad(a\text{ odd}),
\]
and $\delta(x_a,g)=x_{a+g\ (\mathrm{mod}\ 4)}$. Thus $\mathcal A$ is a finite automaton with $4$ states over an alphabet of $8$ letters.
The covering group can also be seen directly: the covering automorphism $x_a\mapsto x_{a+2}$ preserves the outputs, because $a$ and $a+2$ have the same parity, whereas $x_a\mapsto x_{a+1}$ interchanges $\tau$ and $\tau^{-1}$. Finally, by Proposition~\ref{thm:autgroup} the group generated by $\mathcal A$ is $\langle\tau\rangle\cong\mathbb Z_4$. It is cyclic although the family is not automorphic, so the converse of Proposition~\ref{thm:autgroup}(b) does not hold.
\end{example}

\begin{example}\label{ex:UTn-cov}
Consider Example~\ref{ex:UTn}. Since $H$ is normal, we have $N_G(H)=G$. Let $\nu\in N_\kappa$. Then $\kappa(\nu a)=\kappa(\nu)\kappa(a)$ means $(\varphi(\nu)+\varphi(a))^2=\varphi(\nu)^2+\varphi(a)^2$, that is, $2\varphi(\nu)\varphi(a)=0$ for all $a$. Taking $\varphi(a)=1$ we get $\varphi(\nu)=0$. Hence $N_\kappa=H$ and $\mathrm{Cov}(\mathcal A)$ is trivial, although $N_G(H)/H\cong\mathbb Z$.
\end{example}

\begin{example}\label{ex:CnCm-cov}
Consider Example~\ref{ex:non-automorphic}, where $G=C_n*C_m$ with $m>2$, $H=\ker\varphi$ has index $2$, and $\kappa=\theta_{x_0}$. Since $H$ is normal, we have $N_G(H)=G$ and $N_G(H)/H\cong\mathbb Z_2$. Let $\nu\in G\setminus H$, so $\nu=hs$ with $h\in H$. By \eqref{class1} we get
\[
\kappa(\nu t)=\kappa(h)\,\kappa(st)=\kappa(h)\,s\,t^{-1},\qquad
\kappa(\nu)\kappa(t)=\kappa(h)\,s\,t,
\]
and these are different because $t\neq t^{-1}$. Thus $\nu\notin N_\kappa$, so $N_\kappa=H$ and $\mathrm{Cov}(\mathcal A)$ is trivial, whereas $N_G(H)/H\cong\mathbb Z_2$. Together with Example~\ref{ex:UTn-cov}, this gives a second infinite example in which the covering group is strictly smaller than $N_G(H)/H$. By Proposition~\ref{thm:autgroup}, the automaton group is generated by $\theta_{x_0}$ and $\theta_{x_1}$, which agree on $s$ and are inverse to each other on $t$.
\end{example}

\subsection{Linear representations}
The covering group also controls the linear representations that the cocycle rule produces.

\begin{proposition}\label{prop:linrep}
Let $G$ be a finite group, $H\le G$, and let $\theta$ be a family satisfying the cocycle rule \eqref{coset4}, with $\kappa=\theta_{x_H}$ and $\rho=\kappa|_H$. Let $T$ be a right transversal of $H$ with $1\in T$, and for $t\in T$, $g\in G$ let $t\cdot g\in T$ denote the representative of $Htg$. For a representation $\sigma\colon G\to GL_d(\mathbb C)$ put
\[
\mathcal R_\sigma(g)=\sum_{t\in T}E_{t,\,t\cdot g}\otimes\sigma\bigl(\theta_{x_{Ht}}(g)\bigr)\qquad(g\in G),
\]
that is, the $(t,u)$ block of $\mathcal R_\sigma(g)$ is $\sigma(\theta_{x_{Ht}}(g))$ if $u=t\cdot g$ and $0$ otherwise. Then:
\begin{enumerate}[label=\textnormal{(\alph*)}]
\item $\mathcal R_\sigma$ is a representation of $G$ of degree $[G:H]\,d$, and $\mathcal R_\sigma\cong\mathrm{Ind}_H^G(\sigma\circ\rho)$;
\item if all $\theta_{x_{Ha}}$ are bijective, then $|\mathrm{Cov}(\mathcal A)|\le\dim\mathrm{End}_G(\mathcal R_\sigma)$. In particular, if $\mathrm{Cov}(\mathcal A)\neq1$, then $\mathcal R_\sigma$ is reducible for every $\sigma$.
\end{enumerate}
\end{proposition}
\begin{proof}
(a) In the $(t,v)$ block of $\mathcal R_\sigma(g_1)\mathcal R_\sigma(g_2)$ only $u=t\cdot g_1$ contributes, and the block is nonzero only for $v=t\cdot g_1g_2$, where it equals $\sigma\bigl(\theta_{x_{Ht}}(g_1)\,\theta_{x_{Htg_1}}(g_2)\bigr)=\sigma\bigl(\theta_{x_{Ht}}(g_1g_2)\bigr)$ by \eqref{coset4}. Since $\theta_{x_{Ht}}(1)=1$ by \eqref{coset6}, $\mathcal R_\sigma$ is a homomorphism. Next, let $u=t\cdot g$; then $tgu^{-1}\in H$, and \eqref{class1}, \eqref{class2} give
\[
\theta_{x_{Ht}}(g)=\kappa(t)^{-1}\kappa\bigl((tgu^{-1})u\bigr)=\kappa(t)^{-1}\rho(tgu^{-1})\,\kappa(u).
\]
Hence $\mathcal R_\sigma(g)=\mathcal D^{-1}\,\mathcal I(g)\,\mathcal D$, where $\mathcal D=\sum_t E_{t,t}\otimes\sigma(\kappa(t))$ and $\mathcal I(g)=\sum_{t}E_{t,t\cdot g}\otimes(\sigma\circ\rho)\bigl(tg(t\cdot g)^{-1}\bigr)$ is the standard matrix form of $\mathrm{Ind}_H^G(\sigma\circ\rho)$ (its character is given by Frobenius' formula, see \cite[\S7.2]{Serre}).

(b) Let $\nu\in N_\kappa$ and $h\in H$, and put $h'=\nu^{-1}h\nu\in H$. By \eqref{class1} and the definition of $N_\kappa$ (with $a=h'$), $\rho(h)\kappa(\nu)=\kappa(h\nu)=\kappa(\nu h')=\kappa(\nu)\rho(h')$, so
\[
\rho(\nu^{-1}h\nu)=\kappa(\nu)^{-1}\rho(h)\kappa(\nu)\qquad(h\in H).
\]
Put $\tau=\sigma\circ\rho$. Then $\tau^{\nu}\colon h\mapsto\tau(\nu^{-1}h\nu)$ is equivalent to $\tau$ on $H=H\cap\nu H\nu^{-1}$, and the corresponding summand $\langle\tau,\tau^\nu\rangle_H$ in Mackey's formula \cite[\S7.3--7.4]{Serre}
\[
\dim\mathrm{End}_G\bigl(\mathrm{Ind}_H^G\tau\bigr)=\sum_{s\in H\backslash G/H}\bigl\langle\tau|_{H\cap sHs^{-1}},\tau^s\bigr\rangle_{H\cap sHs^{-1}}
\]
is at least $1$. Since $\nu$ normalizes $H$, $H\nu H=\nu H$, so distinct cosets $\nu H\subseteq N_\kappa$ are distinct double cosets. Hence $\dim\mathrm{End}_G(\mathcal R_\sigma)\ge|N_\kappa/H|=|\mathrm{Cov}(\mathcal A)|$ by (a) and Theorem~\ref{prop:cov-action}. If $\mathrm{Cov}(\mathcal A)\ne1$, then $\mathrm{End}_G(\mathcal R_\sigma)\neq\mathbb C$, and $\mathcal R_\sigma$ is reducible by Schur's lemma.
\end{proof}

\begin{remark}\label{rem:linrep}
By Proposition~\ref{prop:linrep}(a), the equivalence class of $\mathcal R_\sigma$ depends only on the virtual endomorphism $\rho$, and not on the transversal data $\kappa(t)$, $t\in T\setminus\{1\}$; so all $(m-1)!\,|H|^{m-1}$ bijective families with the same $\rho$ (Theorem~\ref{thm:classification}(d)) give equivalent representations, although their covering groups may differ (Remark~\ref{rem:cov-strict}). The trace of $\mathcal R_\sigma(g)$ is $\sum\chi_\sigma\bigl(\lambda(x,g)\bigr)$, summed over the states $x$ with $\delta(x,g)=x$, that is, over the loops of $\mathcal A$ labelled by $g$. For the constant families $\theta_{x_{Ha}}=\psi\in\mathrm{Aut}(G)$ one has $\mathcal R_\sigma\cong(\sigma\circ\psi)\otimes\mathbb C[H\backslash G]$, which is reducible for all $\sigma$; irreducible $\mathcal R_\sigma$ can occur only for non-automorphic families. For instance, for $G=D_4=\langle r,s\mid r^4=s^2=1,\ srs=r^{-1}\rangle$, $H=\{1,r^2,s,r^2s\}$, $\rho(r^2)=s$, $\rho(s)=r^2$, $\kappa(r)=r$ and the linear character $\sigma(r)=1$, $\sigma(s)=-1$, one gets
\[
\mathcal R_\sigma(r)=\begin{pmatrix}0&1\\-1&0\end{pmatrix},\qquad
\mathcal R_\sigma(s)=\begin{pmatrix}1&0\\0&-1\end{pmatrix},
\]
the irreducible two-dimensional representation of $D_4$.
\end{remark}

\section{Conclusion}
We have shown that a group $G$, a subgroup $H$ and a family of output maps satisfying the cocycle rule determine, through a single relative presentation, both a Zappa--Sz\'ep product $G\bowtie F(X)$ and a Mealy automaton whose states are the cosets of $H$. The admissible families are classified by one map $\kappa$, whose restriction to $H$ is a virtual endomorphism, and for finite $G$ the bijective families are counted explicitly (Theorem~\ref{thm:classification}). When the output maps are prescribed on generators, explicit conditions on the relators ensure that they define such a product, and for cyclic quotients these conditions are necessary and sufficient (Proposition~\ref{prop:cyclic-converse}). The automorphic families are exactly the constant ones (Corollary~\ref{cor:dichotomy}), and every bijective family yields a bireversible automaton (Proposition~\ref{prop:bireversible}). Our main result identifies the covering group of the automaton with $N_\kappa/H$ (Theorem~\ref{prop:cov-action}). For abelian $G$, every subgroup $K$ with $H\le K\le G$ satisfying a mild condition occurs as $N_\kappa$ (Proposition~\ref{prop:realize}), and the examples show that $N_\kappa$ can be $H$, an intermediate subgroup, or all of $N_G(H)$ (Examples~\ref{ex:UTn-cov}, \ref{ex:Z8} and~\ref{ex:dihedral-2n}). Finally, the covering group bounds the endomorphism algebras of the linear representations attached to the family (Proposition~\ref{prop:linrep}).

We mention three directions for further work. First, by Proposition~\ref{thm:autgroup} the group generated by the automaton is the permutation group $P$ generated by the output maps. For finite $G$, the computations in Remark~\ref{rem:autgroup-data} show that $P$ ranges from the trivial group to the full symmetric group on $G\setminus\{1\}$, and it would be interesting to describe, in terms of $\kappa$, when $P$ is the full symmetric group. Second, Proposition~\ref{prop:linrep} gives only a lower bound for $\dim\mathrm{End}_G(\mathcal R_\sigma)$; a criterion for $\mathcal R_\sigma$ to be irreducible, in terms of $\rho$ and $\kappa$, would complement Theorem~\ref{prop:cov-action}. Third, by Proposition~\ref{prop:bireversible}, for finite $G$, every bijective family yields a finite bireversible automaton, and Glasner and Mozes \cite{GlasnerMozes} associate to every finite automaton a square complex, which is covered by a product of two trees if and only if the automaton is bireversible. The fundamental groups of these complexes are given by presentations of the same shape as \eqref{pre1}, with one relation $x\,g=g'\,x'$ for each transition, but without the relations of $G$. It would be interesting to understand which square complexes, and which groups acting on products of trees, arise from the coset construction.

\section*{Acknowledgements}
\addcontentsline{toc}{section}{Acknowledgements}
The author thanks the late Professor Stephen J. Pride (University of Glasgow) for the discussions during his visits to T\"urkiye in 2012--2014, from which the ideas of this paper originated.

\section*{Declaration of Generative AI Use}
The author used the generative AI tool Claude (Anthropic; Claude Opus 5.5) for language editing, \LaTeX\ formatting, computer-assisted verification, and suggestions on certain statements and examples to improve the presentation and check computations. The author reviewed all statements and proofs and takes full responsibility for the content.


\begin{thebibliography}{99}
\bibitem{Agore} A.~L.~Agore, A.~Chirv\u{a}situ, B.~Ion and G.~Militaru,
\newblock Bicrossed products for finite groups,
\newblock \emph{Algebr.\ Represent.\ Theory} \textbf{12} (2009), 481--488.

\bibitem{AntonenkoBerkovich2007} A.~S.~Antonenko and E.~L.~Berkovich,
\newblock Groups and semigroups defined by some classes of Mealy automata,
\newblock \emph{Acta Cybernet.} \textbf{18} (2007), no.~1, 23--46.

\bibitem{AtesKarpuzCevik} F.~Ate\c{s}, E.~G\"uzel Karpuz and A.~S.~\c{C}evik,
\newblock Examining the defining relations of the Zappa--Sz\'ep product, along with the applications,
\newblock \emph{Discrete Math.} \textbf{349} (2026), no.~12.

\bibitem{BartholdiSilva2021} L.~Bartholdi and P.~V.~Silva,
\newblock Groups defined by automata,
\newblock in: J.-{\'E}.~Pin (ed.), \emph{Handbook of Automata Theory, Vol.~II: Automata in Mathematics and Selected Applications}, EMS Press, Berlin, 2021, pp.~871--911.

\bibitem{Brin} M.~G.~Brin,
\newblock On the Zappa--Sz\'ep product,
\newblock \emph{Comm.\ Algebra} \textbf{33} (2005), 393--424.

\bibitem{BRRW} N.~Brownlowe, J.~Ramagge, D.~Robertson and M.~F.~Whittaker,
\newblock Zappa--Sz\'ep products of semigroups and their $C^*$-algebras,
\newblock \emph{J.\ Funct.\ Anal.} \textbf{266} (2014), no.~6, 3937--3967.

\bibitem{Francoeur} D.~Francoeur,
\newblock On bireversible automata and commensurators of groups in automorphisms of their Cayley graphs,
\newblock preprint, arXiv:2507.09784 (2025).

\bibitem{GilbertWazzan2008} N.~D.~Gilbert and S.~Wazzan,
\newblock Zappa--Sz\'ep products of bands and groups,
\newblock \emph{Semigroup Forum} \textbf{77} (2008), no.~3, 438--455.

\bibitem{GlasnerMozes} Y.~Glasner and S.~Mozes,
\newblock Automata and square complexes,
\newblock \emph{Geom.\ Dedicata} \textbf{111} (2005), 43--64.

\bibitem{Kunze} M.~Kunze,
\newblock Zappa products,
\newblock \emph{Acta Math.\ Hungar.} \textbf{41} (1983), 225--239.

\bibitem{Lavers} T.~G.~Lavers,
\newblock Presentations of general products of monoids,
\newblock \emph{J.\ Algebra} \textbf{204} (1998), 733--741.

\bibitem{Lawson} M.~V.~Lawson,
\newblock A correspondence between a class of monoids and self-similar group actions~I,
\newblock \emph{Semigroup Forum} \textbf{76} (2008), no.~3, 489--517.

\bibitem{MNS} O.~Macedo\'nska, V.~Nekrashevych and V.~Sushchansky,
\newblock Commensurators of groups and reversible automata,
\newblock \emph{Dopov.\ Nats.\ Akad.\ Nauk Ukr.\ Mat.\ Prirodozn.\ Tekh.\ Nauki} (2000), no.~12, 36--39.

\bibitem{Majid} S.~Majid,
\newblock Physics for algebraists: non-commutative and non-cocommutative Hopf algebras by a bicrossproduct construction,
\newblock \emph{J.\ Algebra} \textbf{130} (1990), 17--64.

\bibitem{Nekrashevych} V.~Nekrashevych,
\newblock \emph{Self-Similar Groups},
\newblock Math.\ Surveys Monogr., Vol.~117, American Mathematical Society, Providence, RI, 2005.

\bibitem{Serre} J.-P.~Serre,
\newblock \emph{Linear Representations of Finite Groups},
\newblock Grad.\ Texts in Math., Vol.~42, Springer, New York, 1977.

\bibitem{Sidki} S.~Sidki,
\newblock \emph{Regular Trees and their Automorphisms},
\newblock Monograf\'{\i}as de Matem\'atica, Vol.~56, IMPA, Rio de Janeiro, 1998.

\bibitem{Szep} J.~Sz\'ep,
\newblock On the structure of groups which can be represented as the product of two subgroups,
\newblock \emph{Acta Sci.\ Math.\ (Szeged)} \textbf{12A} (1950), 57--61.

\bibitem{Szep2} J.~Sz\'ep,
\newblock On factorisable, not simple groups,
\newblock \emph{Acta Sci.\ Math.\ (Szeged)} \textbf{13} (1950), 239--241.

\bibitem{Takeuchi} M.~Takeuchi,
\newblock Matched pairs of groups and bismash products of Hopf algebras,
\newblock \emph{Comm.\ Algebra} \textbf{9} (1981), no.~8, 841--882.

\bibitem{Zappa} G.~Zappa,
\newblock Sulla costruzione dei gruppi prodotto di due dati sottogruppi permutabili tra loro,
\newblock in: \emph{Atti del Secondo Congresso dell'Unione Matematica Italiana}, Bologna, 1940, Edizioni Cremonese, Rome, 1942, pp.~119--125.

\end{thebibliography}
\end{document}